\ifdefined\pdfinfoomitdate\pdfinfoomitdate=1\relax\fi
\ifdefined\pdftrailerid\pdftrailerid{}\fi

\documentclass[11pt,letterpaper,reqno]{amsart}

\usepackage[T1]{fontenc}
\usepackage{lmodern}
\usepackage{mathtools,amssymb}
\ifdefined\pdfglyphtounicode
  \pdfglyphtounicode{simequal}{2245}
  \pdfglyphtounicode{notsimequal}{2247}
\fi
\usepackage{microtype}
\usepackage[hmargin=1.1in,vmargin=1.04in]{geometry}
\usepackage{enumitem,needspace}
\usepackage{tikz}
\usetikzlibrary{arrows.meta,decorations.markings}
\usepackage[unicode,hidelinks,bookmarksnumbered]{hyperref}
\usepackage{bookmark}

\hypersetup{
  pdfauthor={Weizhe Niu},
  pdftitle={Exotic Brunnian links in the \(4\)-sphere},
  pdfsubject={Essential embeddings, satellite two-links and cyclic surgery},
  pdfkeywords={two-knot, sphere link, Bing double, \(4\)-manifold, cyclic cover}}
\setlist[enumerate]{label=\textup{(\roman*)}}
\newtheorem{mainthm}{Theorem}

\newtheorem{theorem}{Theorem}[section]
\newtheorem{proposition}[theorem]{Proposition}
\newtheorem{lemma}[theorem]{Lemma}
\newtheorem{corollary}[theorem]{Corollary}
\theoremstyle{definition}
\newtheorem{definition}[theorem]{Definition}
\numberwithin{equation}{section}

\newcommand{\Z}{\mathbb Z}
\newcommand{\R}{\mathbb R}
\newcommand{\Int}{\operatorname{int}}
\newcommand{\id}{\mathrm{id}}

\newcommand{\NN}[1]{\langle\!\langle #1\rangle\!\rangle}
\newcommand{\csum}{\mathbin{\#}}
\newcommand{\p}{\mathbf p}
\newcommand{\cD}{\mathcal D}

\title{Exotic Brunnian links in the \(4\)-sphere}
\author{Weizhe Niu}
\address{Yau Mathematical Sciences Center, Tsinghua University}
\email{weizheniu@mail.tsinghua.edu.cn}


\begin{document}

\begin{abstract}
For every \(m\geq 2\), we construct infinitely many
exotic Brunnian links of \(m\) two-spheres in \(S^4\)
with pairwise nondiffeomorphic complements.
We obtain analogous families of links of properly
embedded \(2\)-disks in \(D^4\) with a fixed unlink
as boundary.
Both constructions use a recent result of OpenAI
on two-knots.

We also show that a two-knot admits an inverse under
connected sum if and only if its open complement is
diffeomorphic to that of the unknot.
\end{abstract}
\maketitle
\setcounter{tocdepth}{1}

\section{Introduction}

Suppose two disjoint \(2\)-spheres in the standard smooth
\(S^4\) each bound a smooth \(3\)-ball.
Suppose also that their union is topologically ambiently
isotopic to the unlink.
Can the two spanning \(3\)-balls be chosen disjointly?

For \(m\geq2\), let \(U_m\) denote the \(m\)-component
unlink of \(2\)-spheres in \(S^4\).
We call a link of \(m\) smooth \(2\)-spheres
\emph{exotic Brunnian} if it is topologically ambiently
isotopic to \(U_m\), every proper sublink is smoothly
ambiently isotopic to an unlink, but no diffeomorphism
of \(S^4\) carries the whole link to \(U_m\).

Our construction starts with a two-knot \(K\), that is,
a smoothly embedded \(2\)-sphere in \(S^4\).
Let \(\nu K\) be a closed tubular neighborhood of \(K\)
and let \(E=S^4\setminus\Int\nu K\) be its exterior.
Our existence results require
\begin{equation}\label{eq:companion}
    \pi_1 E\cong\Z,\qquad
    \Int E\ncong S^1\times\R^3.
\end{equation}
For smooth manifolds, we use \(\cong\) to denote
diffeomorphism, with no markings or orientation
restrictions.
Since the punctured tubular neighborhood
\(\nu K\setminus K\) is diffeomorphic to
\(\partial E\times(0,1]\), the open complement
\(S^4\setminus K\) is obtained from \(E\) by attaching
an open-ended collar along its boundary.
Absorbing this collar gives a diffeomorphism
\(\Int E\cong S^4\setminus K\).

Let \(x_1,\ldots,x_m\) be a free basis of
\(\pi_1(S^4\setminus U_m)\) consisting of meridians.
Given a word \(w\) in these generators, choose an
embedded circle \(\gamma\) in the complement of \(U_m\)
representing \(w\).
We call \(\gamma\) the \emph{axis}.
Let \(T\) be a closed tubular neighborhood of \(\gamma\)
disjoint from \(U_m\).
Since every smoothly embedded circle in \(S^4\) is
unknotted, we have
\[
    S^4\setminus\Int T\cong S^2\times D^2.
\]
Choose an orientation-preserving diffeomorphism
\[
    f\colon S^4\setminus\Int T\longrightarrow\nu K.
\]
We call the image \(L_w=f(U_m)\) a \emph{satellite link}
of \(K\) with axis \(\gamma\).
Our main results concern the relationship between the
word \(w\) and the smooth properties of \(L_w\).

Ordinary surgery on \(L_w\) consists of replacing a tubular
neighborhood \(S^2\times D^2\) of each component by
\(D^3\times S^1\), identifying the meridian with the
\(S^1\) factor.

\begin{mainthm}\label{thm:A}
Suppose that \(K\) satisfies \eqref{eq:companion}.
Let \(m\geq 2\) and let \(w\) be a nontrivial word in the
free group generated by \(x_1,\ldots,x_m\).
Assume that, for each \(i\), the word obtained from \(w\)
by setting \(x_i=1\) represents the identity. Then the satellite link \(L_w\) has the following properties:
\begin{enumerate}
    \item \(L_w\) is exotic Brunnian.
    \item The fundamental group of its complement is freely
    generated by the meridians of its components.
    \item Its compact exterior, open complement and ordinary
    surgery manifold are each homeomorphic, but not
    diffeomorphic, to the corresponding manifold associated
    with the unlink \(U_m\).
\end{enumerate}
\end{mainthm}

We take as a hypothesis the existence of such a \(K\), asserted in
OpenAI's December 4, 2026 preprint \cite[Theorems~1.1 and~1.2]{OAI}.
Here we use the degree-one case of Theorem~1.2,
which asserts that the open complement of \(K\)
is not diffeomorphic to \(S^1\times\R^3\).

It is worth emphasizing that, once the existence of
such a two-knot is assumed, our proofs of exoticness
are purely geometric and require no gauge theory.

As an application of Theorem~\ref{thm:A}, consider the
Bing double of \(K\).
Recall the description of the Bing double in terms
of four parallel copies of a sphere joined by two
tubes~\cite[Remark~2.5]{HKM}.
In the product neighborhood \(S^2\times D^2\),
regard \(D^2\) as the unit disk in \(\mathbb C\).
Choose \(0<a<1\) and \(0<\alpha<\pi/2\), and take
the four parallel spheres at the points
\(\pm a\) and \(\pm ae^{\mathrm{i}\alpha}\).
Let \(I_1\) and \(I_2\) be the straight segments
joining the points of the respective pairs.

Choose disjoint disks \(\Delta_1,\Delta_2\subset S^2\)
around opposite poles.
For each pair, remove the interiors of the copies
of \(\Delta_i\) and join the resulting boundary
circles by the annulus \(\partial\Delta_i\times I_i\).
After rounding corners, this gives the Bing double:
in the projection onto the real normal coordinate,
the first tube passes over one sheet of the second
pair and under the other, giving the clasp in
\cite[Figure~3]{HKM}.

For the standard sphere, regard \(S^4\) as the boundary
of \(D^3\times D^2\), with corners rounded.
Each of the four parallel spheres \(S^2\times\{z\}\)
bounds a \(3\)-ball obtained by joining
\(S^2\times[z,z/|z|]\) to \(D^3\times\{z/|z|\}\),
where \([z,z/|z|]\) is the radial segment in \(D^2\).
Attaching the \(3\)-dimensional \(1\)-handles
\(\Delta_i\times I_i\) to the corresponding pairs
of balls gives two disjoint spanning \(3\)-balls
for the Bing double. The core circle \(\{0\}\times S^1\) of \(D^3\times S^1\)
meets these balls alternately, with opposite signs
at the two intersections with each ball.
Thus, with respect to suitable based meridians
dual to these spanning balls, the core circle
represents the commutator
\[
    w=x_1x_2x_1^{-1}x_2^{-1}.
\]
Taking \(D^3\times S^1\) as the tubular neighborhood
of the axis and transporting the pattern in its
complement into \(\nu K\) by the product identification
gives the satellite description of the Bing double
in~\cite[Remark~2.6]{HKM}.
Since \(w\) is nontrivial and becomes trivial upon
setting either generator equal to \(1\),
Theorem~\ref{thm:A} implies that the Bing double of \(K\)
is exotic Brunnian under the assumption
\eqref{eq:companion}.
This gives an affirmative answer to the existence
question of Bais, Benyahia, Malech and
Torres~\cite[Question~E, p.~38]{BBMT}, already in \(S^4\).

Related Brunnian phenomena have been studied in other
\(4\)-manifolds. Auckly, Kim, Melvin and Ruberman
\cite[Theorem~B]{AKMR} construct smoothly distinct ordered
links whose corresponding proper sublinks are smoothly
isotopic. Malech
\cite[Theorem~5.3.1 and Corollary~5.3.2]{Malech}
establishes smooth unlinking of proper sublinks for certain
exotic sphere links constructed in~\cite{BBMT}.
In contrast, Theorem~\ref{thm:A} concerns exotic Brunnian
links in the standard smooth \(S^4\).

In \(S^4\), Kim, Nahm and Tatsuoka~\cite[Theorem~1.2]{KNT}
construct Brunnian links of spanning \(3\)-balls relative to
fixed unlinked boundary spheres. The two-component case was
independently established by Niu~\cite[Theorem~B]{NiuBrunnian}.

We next show that varying the axis produces infinitely many
exotic Brunnian links. Write \([a,b]=aba^{-1}b^{-1}\) and
define longer commutators recursively by
\([a_1,\ldots,a_m]=[a_1,[a_2,\ldots,a_m]]\).
For \(m\geq 2\) and a tuple \(\p=(p_1,\ldots,p_m)\) of
positive integers, consider the word
\begin{equation}\label{eq:word}
    w_{\p}=[x_1^{p_1},\ldots,x_m^{p_m}].
\end{equation}
The word \(w_{\p}\) is nontrivial and becomes trivial
whenever any one of the \(x_i\) is set equal to \(1\).

\begin{mainthm}\label{thm:B}
Suppose that \(K\) satisfies \eqref{eq:companion}.
For every \(m\geq 2\), there exist infinitely many exotic
Brunnian \(m\)-component sphere links in \(S^4\) with
pairwise nondiffeomorphic compact exteriors, open
complements and ordinary surgery manifolds.

More precisely, if \(\p'\) is not a permutation of
\(\p\), then the links
\(L_{w_{\p}}\) and \(L_{w_{\p'}}\) have nondiffeomorphic
compact exteriors, nondiffeomorphic open complements
and nondiffeomorphic ordinary surgery manifolds.
\end{mainthm}

Theorem~\ref{thm:B} also has a relative version for disk links
in the \(4\)-ball. Hayden, Kjuchukova, Krishna, Miller, Powell
and Sunukjian~\cite[Theorem~1.1]{HKK} construct exotic pairs
of Brunnian disk links and infinite families of surface links
with one genus-one component. They ask for infinite families
consisting entirely of disks~\cite[\S1.4(2), p.~847]{HKK}.
Under the assumption \eqref{eq:companion},
Corollary~\ref{cor:disks} gives such families with fixed
unlink boundary.

\subsection*{The dimension restriction}
This phenomenon is specific to dimension four.
For \(n\geq 1\) with \(n\ne 2\), topological unlinking
of smooth \(n\)-sphere links in \(S^{n+2}\) implies
smooth unlinking, as follows from Komatsu's
theorem~\cite[Theorem~1]{Komatsu} and its
correction~\cite{Correction}.
We give the argument in Appendix~\ref{app:unlinking}.

For locally flat embeddings of closed connected orientable
surfaces in \(S^4\), an infinite cyclic knot group
characterizes topological unknotting. The genus-zero case is due to Freedman
\cite[Theorem~11.7A]{FQ}, and the case of genus at least
three is due to Conway and Powell
\cite[Theorem~1.1]{CP}.
The remaining cases of genus one and two are established
in a recent preprint of Conway
\cite[Theorem~1.1]{Conway}.

In the smooth category, Kawauchi
\cite[Corollary~1.3]{KaStable} asserts that every
surface-knot with infinite cyclic knot group is smoothly
unknotted, and in \cite[v3, Theorem~1.1]{KaFree} extends
this assertion to disconnected surface links whose
fundamental groups are freely generated by meridians.
The assumption \eqref{eq:companion} contradicts the
former assertion, while under the same assumption
Theorem~\ref{thm:A} gives counterexamples to the latter
even among sphere links whose proper sublinks are
smoothly unlinked.
In particular, these examples give a negative answer
to the smooth version of Problem~1.55(B) in
Kirby's list~\cite{Kirby}.

\medskip
\noindent\textbf{Organization.}
In Section~\ref{sec:essential}, we establish a criterion
for essential embeddings and characterize two-knots admitting
inverses under connected sum.
In Section~\ref{sec:axis}, we develop the satellite
construction and prove Theorem~\ref{thm:A}.
In Section~\ref{sec:cyclic}, we introduce the cyclic surgery
invariant, prove Theorem~\ref{thm:B} and establish its
relative version for disk links.

\medskip
\noindent\textbf{Use of AI.}
Following OpenAI's announcement of its results on
two-knots, I began thinking about the question of existence of exotic Brunnian links.
With the help of ChatGPT 6.2, I developed a preliminary
proof using these results.
ChatGPT 6.3 Astra subsequently identified and corrected
errors in the argument, suggested further consequences,
and assisted with the preparation of the manuscript.
I have read and understood all the arguments in this
paper and edited the manuscript myself.
I take full responsibility for its contents.

\section{Essential embeddings}\label{sec:essential}

Every two-knot exterior embeds smoothly in \(D^4\),
since it is a compact subset of \(S^4\setminus\{p\}\cong\R^4\)
for any point \(p\) on the knot.
However, such an embedding induces the trivial homomorphism
on fundamental groups.
We call a smooth embedding \emph{essential} if it induces
a nontrivial homomorphism on fundamental groups.

Throughout the paper, we write
\[
    H=S^1\times D^3,\qquad
    J_m=\mathop{\#}\nolimits^m(S^1\times S^3),
    \qquad J_0=S^4.
\]
\Needspace{13\baselineskip}
\begin{theorem}\label{thm:essential}
Let \(A\) be a compact connected smooth \(4\)-manifold with
\(\partial A\cong S^1\times S^2\) such that
\(\pi_1\partial A\to\pi_1 A\) is an isomorphism. The following are
equivalent.
\begin{enumerate}
\item There is an essential embedding \(A\hookrightarrow J_m\)
for some \(m\).
\item There is a smooth embedding \(A\hookrightarrow\Int H\) inducing
an isomorphism on fundamental groups.
\item \(\Int A\cong S^1\times\R^3\).
\end{enumerate}
\end{theorem}

Since \(\pi_1 A\cong\Z\) and \(\pi_1 J_m\) is free,
every essential embedding in \textup{(i)} induces an
injective homomorphism on fundamental groups.
Note that \textup{(iii)} concerns only the interior of \(A\)
and does not assert that \(A\) is diffeomorphic to \(H\).

The main steps in the proof of Theorem~\ref{thm:essential}
are to establish the implications \textup{(i)} implies
\textup{(ii)} and \textup{(ii)} implies \textup{(iii)}.
For the first implication, we use finite covers and
surgery on circles in the complement of \(A\).
For the second, we construct an exhaustion of \(\Int A\)
by embedded copies of \(H\).
We first establish the auxiliary results needed for
these arguments.

\subsection*{Circle isotopies and surgery}

We begin by recalling some facts about isotopies of
embedded circles and surgery on circles in smooth
\(4\)-manifolds.

Let \(M\) be a smooth \(4\)-manifold, possibly with
boundary. Suppose that
\(\gamma_1,\ldots,\gamma_k\) and
\(\gamma'_1,\ldots,\gamma'_k\) are two families of
smooth embeddings of \(S^1\) into \(\Int M\), with
pairwise disjoint images within each family.
If \(\gamma_i\) and \(\gamma'_i\) are freely homotopic
for each \(i\), then the two families are smoothly
ambiently isotopic in \(\Int M\).

Indeed, choose a smooth homotopy between each pair
of corresponding embeddings.
By general position, we may perturb these homotopies,
keeping their endpoints fixed, so that they define
a family of embeddings at each time.
To see this, note that the vanishing of the derivative
in the circle direction is a condition of codimension
four on a two-dimensional parameter space.
Similarly, the coincidence of the images of two
distinct points at the same time is a condition of
codimension four on a three-dimensional parameter
space.
Relative transversality therefore allows us to avoid
both phenomena.
The resulting isotopy extends to an ambient isotopy
with compact support in \(\Int M\)
\cite[Chapter~8, Theorem~1.3]{Hirsch}.

Suppose further that we have chosen tubular neighborhoods
of the circles in both families.
By shrinking these neighborhoods towards their core
circles and using the uniqueness of tubular neighborhoods,
we may arrange that the ambient isotopy carries the
chosen neighborhoods of the first family onto those
of the second.
Here we only identify the images of the tubular
neighborhoods, without prescribing their product
coordinates.

We will also use the fact that any two smooth embeddings
of \(D^4\) into the interior of a connected oriented
\(4\)-manifold are ambiently isotopic, provided that
they induce the same orientation
\cite[Chapter~8, Theorem~3.1]{Hirsch}.
The same holds for two finite ordered families of
disjoint embedded \(4\)-balls.
This follows by shrinking the balls in local coordinates
and moving their centers and frames along suitable paths.

Recall that surgery on a framed embedded circle
\(\gamma\) in \(\Int M\) consists of removing the
interior of its tubular neighborhood \(S^1\times D^3\)
and attaching \(D^2\times S^2\) along the boundary,
using the identification determined by the framing.
The sphere \(\{0\}\times S^2\) in the attached piece
is called the \textit{belt sphere} of the surgery. By general position, removing the tubular neighborhood
of \(\gamma\) does not change the fundamental group.
Van Kampen's theorem then shows that surgery on
\(\gamma\) quotients \(\pi_1 M\) by the normal closure
of the element represented by \(\gamma\).

The following lemma describes the connected finite
covers of \(J_m\) and the effect of surgery on circles
representing elements of a free basis of its fundamental
group. The surgery calculation for arbitrary framings
is due to Akhmedov and Park~\cite[Proposition~4]{AP}.
We also keep track of the belt spheres and the circles
on which no surgery is performed.

\begin{lemma}\label{lem:basis}
\begin{enumerate}
    \item Every connected finite cover of \(J_m\) of
    degree \(d\) is diffeomorphic to \(J_{1+d(m-1)}\).

    \item Let \(N\) be a closed simply connected oriented
    smooth \(4\)-manifold, and let
    \(\gamma_1,\ldots,\gamma_s\) be pairwise disjoint
    oriented embedded circles in \(J_s\csum N\)
    representing the conjugacy classes of the elements
    of a free basis of \(\pi_1(J_s\csum N)\).
    For \(0\leq k\leq s\), performing surgery on
    \(\gamma_1,\ldots,\gamma_k\), with any choice of
    normal framings, gives a manifold diffeomorphic to
    \[
        J_{s-k}\csum N.
    \]
    Moreover, the belt spheres of these surgeries bound
    pairwise disjoint smoothly embedded \(3\)-balls,
    and the diffeomorphism can be chosen to carry
    the remaining circles \(\gamma_{k+1},\ldots,\gamma_s\)
    to product circles \(S^1\times\{p\}\) in distinct
    \(S^1\times S^3\) summands.
\end{enumerate}

In particular, given \(s\geq1\) pairwise disjoint
embedded circles representing the conjugacy classes
of the elements of a free basis of \(\pi_1 J_s\),
performing surgery on all but one of them and then
removing the interior of a tubular neighborhood of
the remaining circle gives a manifold diffeomorphic
to \(H=S^1\times D^3\).
\end{lemma}

\Needspace{6\baselineskip}
\begin{proof}
Let \(H_m=\natural^m H\) be the boundary connected sum
of \(m\) copies of \(H\), with \(H_0=D^4\).
Recall that \(J_m\) is the double of \(H_m\).
The inclusions
\[
    \partial H_m\hookrightarrow H_m\hookrightarrow J_m
\]
induce isomorphisms on fundamental groups.
Consequently, the fold map \(J_m\to H_m\), which
restricts to the identity on each copy of \(H_m\),
induces an isomorphism on fundamental groups.
Thus every connected \(d\)-fold cover of \(J_m\)
is obtained by pulling back a connected \(d\)-fold
cover \(\widetilde H\) of \(H_m\) along this map.
The resulting cover is the double of \(\widetilde H\).

Lifting the handle decomposition of \(H_m\) gives
\(d\) \(0\)-handles and \(dm\) \(1\)-handles in
\(\widetilde H\).
Choose a spanning tree of the graph determined by
these handles. The \(0\)-handles and the \(d-1\)
\(1\)-handles corresponding to this tree form a
single \(4\)-ball. Hence \(\widetilde H\) is
diffeomorphic to \(H_{1+d(m-1)}\), and its double
is diffeomorphic to \(J_{1+d(m-1)}\).
This proves \textup{(i)}.

To prove \textup{(ii)}, recall that by Laudenbach and
Po\'enaru~\cite[Lemma~2]{LP}, every outer automorphism
of \(\pi_1 H_s\) is realized by a diffeomorphism
of \(H_s\).
By choosing such diffeomorphisms to be products near
the boundary and doubling them, we see that every
outer automorphism of \(\pi_1 J_s\) is also realized
by a diffeomorphism of \(J_s\).
Interchanging the two copies of \(H_s\) if necessary,
we may choose these diffeomorphisms to be orientation
preserving without changing the induced outer
automorphisms.
By the ball isotopy result preceding this lemma,
we may further arrange that these diffeomorphisms
are the identity near the ball used to form the
connected sum with \(N\).
They therefore extend by the identity to
diffeomorphisms of \(J_s\csum N\).

Since the circles \(\gamma_1,\ldots,\gamma_s\)
represent the conjugacy classes of the elements of
a free basis, we may therefore assume that each
\(\gamma_i\) is freely homotopic to a product circle
in the \(i\)th summand \(S^1\times S^3\).
By the circle isotopy result proceeding the lemma, we may further
assume that the \(\gamma_i\) are these product circles.

The exterior of a product circle in \(S^1\times S^3\)
is diffeomorphic to \(H\).
Since every diffeomorphism of \(\partial H\) extends
over \(H\)~\cite[proof of Theorem~A, pp.~341--342]{LP},
the result of surgery, together with its belt sphere,
is independent of the framing.
Using the product gluing, we obtain
\[
    (S^1\times D^3)\cup_{S^1\times S^2}(D^2\times S^2)
    =\partial(D^2\times D^3)\cong S^4,
\]
in which the belt sphere bounds a smooth \(3\)-ball.

Applying the ball isotopy result preceding this lemma
in the complement of the belt sphere, we may move
the connected sum balls away from its spanning ball.
Applying the inverse of the resulting diffeomorphism
to the spanning ball gives a spanning ball disjoint
from the original connected sum balls.
Thus surgery on \(\gamma_1,\ldots,\gamma_k\) gives
\(J_{s-k}\csum N\), with the belt spheres bounding
pairwise disjoint smooth \(3\)-balls and the remaining
circles in product position.
This proves \textup{(ii)}.

In particular, after performing surgery on all but
one of the given circles in \(J_s\), removing the
interior of a tubular neighborhood of the remaining
product circle gives \(H\).
\end{proof}

\subsection*{A gluing construction}

To prove that \textup{(ii)} implies \textup{(iii)} in
Theorem~\ref{thm:essential}, we will use the following
construction to find a copy of \(H\) in \(\Int A\)
containing any given compact subset of \(\Int A\) in
its interior. The idea is to construct a manifold by gluing together
two copies of \(A\) and an auxiliary manifold \(B\),
and then identify the resulting manifold in two
different ways. This argument is inspired by the
Eilenberg swindle discussed in Gompf~\cite[\S2]{Gompf}.

Let \(A_1,\ldots,A_k\) be compact connected smooth
\(4\)-manifolds, each equipped with a diffeomorphism
\(\partial A_i\to S^1\times S^2\), which we call a
\emph{boundary marking}.
Choose pairwise disjoint closed balls
\(D_1^3,\ldots,D_k^3\subset\Int D^3\), with coordinates
obtained by translating and rescaling \(D^3\).
We define \(P(A_1,\ldots,A_k)\) by attaching \(A_i\)
to the boundary component \(S^1\times\partial D_i^3\) of
\[
              S^1\times\left(D^3\setminus
                  \bigcup_{i=1}^k\Int D_i^3\right)
\]
using its boundary marking and the chosen coordinates,
for each \(i\).
By isotoping the balls \(D_i^3\) in \(D^3\) relative
to \(\partial D^3\), respecting their chosen coordinates,
we may permute the attached manifolds while preserving
their markings and fixing the boundary of
\(P(A_1,\ldots,A_k)\) pointwise.
If \(P(A_1,\ldots,A_k)\cong H\), the extension result
for diffeomorphisms of \(\partial H\) allows us to
choose a diffeomorphism agreeing with the natural
identification
\[
    \partial P(A_1,\ldots,A_k)=S^1\times S^2=\partial H
\]
on the boundary.

\begin{lemma}\label{lem:partner}
Let \(A\) be a compact connected smooth \(4\)-manifold
with \(\partial A\cong S^1\times S^2\) such that the
inclusion \(\partial A\hookrightarrow A\) induces an
isomorphism on fundamental groups.
Suppose that there is a smooth embedding
\(A\hookrightarrow\Int H\) inducing an isomorphism
on fundamental groups.
Then there is a compact connected smooth \(4\)-manifold
\(B\) with \(\partial B\cong S^1\times S^2\) and a
choice of boundary markings for \(A\) and \(B\) such that
\(P(A,B)\cong H\).
\end{lemma}
\begin{proof}
Identify \(A\) with its image in \(\Int H\) and let
\(W=H\setminus\Int A\).
Since \(\partial A\) is connected, so is \(W\).
Let \(B\) be the manifold obtained by replacing \(A\)
with a copy \(H'\) of \(H\), using a choice of
diffeomorphism \(\partial A\to\partial H'\).

Since the inclusions \(\partial A\hookrightarrow A\)
and \(\partial H'\hookrightarrow H'\) induce
isomorphisms on fundamental groups, van Kampen's
theorem gives isomorphisms
\[
    \pi_1 H\longleftarrow\pi_1 W\longrightarrow\pi_1 B.
\]
Moreover, by hypothesis, both
\(\partial H\hookrightarrow W\) and
\(\partial A\hookrightarrow W\) induce isomorphisms
on fundamental groups.
It follows that the inclusions of \(H'\) and
\(\partial B\) into \(B\) also induce isomorphisms
on fundamental groups.

Choose a collar of \(\partial B\) identified with
\[
    S^1\times(D^3\setminus\Int D_0^3),
\]
where \(D_0^3\) is a smaller concentric ball in \(D^3\).
Let \(D_1^3\) be a small ball contained in
\(\Int D^3\setminus D_0^3\).
Since the core circle of \(H'\) and the core circle
of \(S^1\times D_1^3\) both represent generators
of \(\pi_1 B\cong\Z\), they are freely homotopic
after a suitable choice of orientations.
By the circle isotopy and tubular neighborhood
results preceding Lemma~\ref{lem:basis}, there is
an ambient isotopy of \(B\), fixed near \(\partial B\),
carrying \(H'\) onto \(S^1\times D_1^3\).

Let \(B_0\) be the manifold obtained from \(B\)
by removing the chosen collar, so that \(B_0\cong B\).
After applying the isotopy, replacing
\(S^1\times D_1^3\) with \(A\) using the transported
gluing map recovers a manifold diffeomorphic to \(H\).
On the other hand, this manifold is obtained by
attaching \(B_0\) and \(A\) to
\[
    S^1\times
    \bigl(D^3\setminus(\Int D_0^3\cup\Int D_1^3)\bigr).
\]
Consequently, for suitable markings of \(A\) and \(B\),
we have \(P(A,B)\cong H\).
\end{proof}
We now prove Theorem~\ref{thm:essential}.
\begin{proof}[Proof of Theorem~\ref{thm:essential}]
Suppose first that \textup{(i)} holds, and identify \(A\)
with its image in \(J_m\).
Let \(w\in\pi_1 J_m\) be the image of a generator
of \(\pi_1 A\).
By Marshall Hall's theorem
\cite[Corollary~6.3]{Stallings}, there is a finite-index
subgroup \(G\leq\pi_1 J_m\) containing \(\langle w\rangle\)
as a free factor.
In particular, \(w\) belongs to a free basis of \(G\).

Since the image of \(\pi_1 A\) is contained in \(G\),
the embedding of \(A\) lifts to the connected covering
of \(J_m\) corresponding to \(G\).
By Lemma~\ref{lem:basis}, this covering manifold is
diffeomorphic to \(J_s\) for some \(s\).

The whole image of \(\pi_1 A\) lies in this subgroup. Thus the embedding
lifts to the corresponding cover \(J_s\) of \(J_m\), by
Lemma~\ref{lem:basis}. We can do all the remaining surgery outside \(A\).
Indeed, \(J_s\setminus\Int A\) is connected since every component meets
the connected boundary of \(A\). Its inclusion induces an isomorphism
on \(\pi_1\) by van Kampen, since \(\partial A\to A\) does. We will use
this observation in other ambient manifolds as well.

Choose a free basis \(w,w_2,\ldots,w_s\) of \(\pi_1 J_s\).
Since the inclusion \(J_s\setminus\Int A\hookrightarrow J_s\)
induces an isomorphism on fundamental groups, we may
represent these elements by pairwise disjoint embedded
circles \(\gamma_1,\ldots,\gamma_s\) in \(J_s\setminus A\),
where \(\gamma_1\) represents \(w\). Perform surgery on \(\gamma_2,\ldots,\gamma_s\)
and then remove the interior of a tubular neighborhood
of \(\gamma_1\).
By Lemma~\ref{lem:basis}, the resulting manifold is
diffeomorphic to \(H\).
Since all these operations take place away from \(A\),
we obtain a smooth embedding \(A\hookrightarrow\Int H\).

Moreover, surgery kills the generators \(w_2,\ldots,w_s\),
while removing the tubular neighborhood of \(\gamma_1\)
does not change the fundamental group.
Thus the image of \(w\) generates the fundamental group
of the resulting manifold.
It follows that the embedding \(A\hookrightarrow\Int H\)
induces an isomorphism on fundamental groups.
This proves that \textup{(i)} implies \textup{(ii)}.

Now suppose that \textup{(ii)} holds.
Fix a compact subset \(C\subset\Int A\).
We will construct a smoothly embedded copy of \(H\)
in \(\Int A\) containing \(C\) in its interior and
whose inclusion into \(A\) induces an isomorphism on
fundamental groups.
Use the pair of Lemma~\ref{lem:partner}, repeating the same marked
copy of \(A\), to form \(P(A_1,B,A_2)\).

Choose a ball in \(\Int D^3\) containing the two
balls corresponding to \(A_1\) and \(B\), but disjoint
from the ball corresponding to \(A_2\)
(see Figure~\ref{fig:three}).
This determines a submanifold \(T\) of \(P(A_1,B,A_2)\)
diffeomorphic to \(P(A_1,B)\cong H\), with
\(A_1\subset\Int T\). Similarly, by choosing a ball containing the two
balls corresponding to \(B\) and \(A_2\), but disjoint
from the ball corresponding to \(A_1\), we obtain
a submanifold diffeomorphic to \(P(B,A_2)\cong H\).
We may choose this diffeomorphism to agree with
the prescribed identification of its boundary with
\(\partial H\). Using this diffeomorphism, we may identify
\(P(A_1,B,A_2)\) with
\[
    A_1\cup_{\partial A_1}
    \bigl(S^1\times(D^3\setminus\Int D_1^3)\bigr).
\]
Since \(D^3\setminus\Int D_1^3\cong S^2\times[0,1]\),
we obtain a diffeomorphism
\[
    \varphi\colon P(A_1,B,A_2)\longrightarrow
    A_1\cup_{\partial A_1}(\partial A_1\times[0,1])
\]
fixing \(A_1\) pointwise.
In particular, \(\varphi(T)\) is a copy of \(H\)
containing \(A_1\) in its interior.

\begin{figure}[htbp]
\centering
\begin{tikzpicture}[x=1pt,y=1pt,line cap=round,line join=round,
                    every node/.style={inner sep=1.4pt}]
  \foreach \pos/\mid in {0/-26,199/26}{
    \begin{scope}[shift={(\pos,0)}]
      \draw[line width=.62pt] (0,0) ellipse (88 and 34);
      \filldraw[draw=black,fill=black!10,line width=.88pt]
        (\mid,0) ellipse (48 and 24);
      \foreach \x/\lab in {-52/A_1,0/B,52/A_2}{
        \filldraw[draw=black,fill=white,line width=.54pt]
          (\x,0) circle (13);
        \node at (\x,0) {$\lab$};
      }
    \end{scope}
  }
\end{tikzpicture}
\caption{Two groupings in the base \(D^3\). The shaded region with
its two insertions gives \(T\) on the left. On the right it can be
replaced by a product, leaving a collar on \(A_1\).}\label{fig:three}
\end{figure}
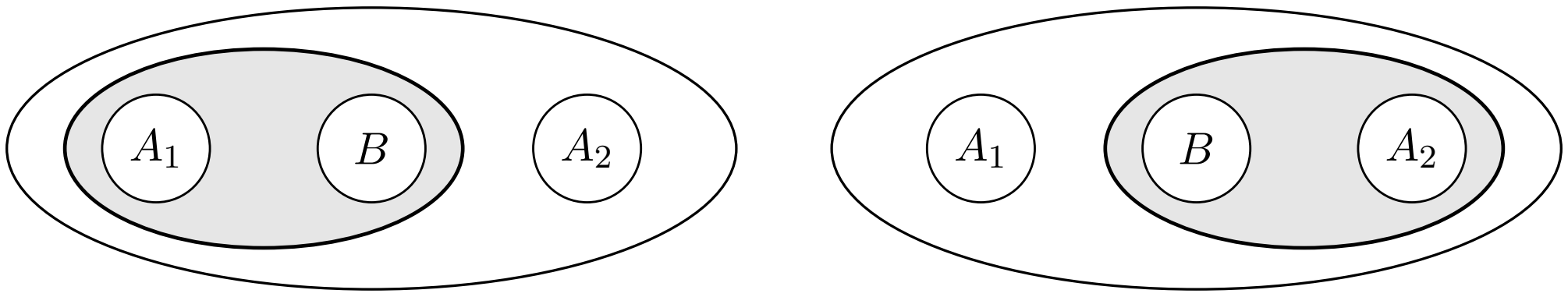

\Needspace{5\baselineskip}
Since attaching a collar to \(A_1\) does not change
its homotopy type, the inclusion
\(A_1\hookrightarrow P(A_1,B,A_2)\) induces an
isomorphism on fundamental groups.
This isomorphism factors as
\[
    \pi_1 A_1\longrightarrow\pi_1 T
    \longrightarrow\pi_1 P(A_1,B,A_2),
\]
where both homomorphisms are induced by inclusions.
Since all three groups are infinite cyclic, both
homomorphisms are isomorphisms.

Choose a collar of \(\partial A_1\) in \(A_1\)
disjoint from \(C\).
By compressing this collar together with the attached
collar, we obtain a diffeomorphism
\[
    \psi\colon
    A_1\cup_{\partial A_1}(\partial A_1\times[0,1])
    \longrightarrow A_1
\]
fixing \(C\) pointwise. The composite
\[
    \Phi=\psi\circ\varphi\colon
    P(A_1,B,A_2)\longrightarrow A_1
\]
is therefore a diffeomorphism fixing \(C\) pointwise.
Since \(C\subset\Int T\) and
\(T\subset\Int P(A_1,B,A_2)\), we have
\[
    C\subset\Int\Phi(T)\subset\Phi(T)\subset\Int A_1.
\]
Moreover, since the inclusion \(T\hookrightarrow
P(A_1,B,A_2)\) induces an isomorphism on fundamental
groups, so does the inclusion \(\Phi(T)\hookrightarrow A_1\).
Thus \(\Phi(T)\) is the required copy of \(H\) in
\(\Int A_1\).

Choose an increasing sequence of compact subsets
\(C_1,C_2,\ldots\) of \(\Int A\) whose union is
\(\Int A\).
By the construction above, there is a copy \(T_1\)
of \(H\) in \(\Int A\) containing \(C_1\) in its interior.
Inductively, having constructed \(T_j\), we apply
the same construction to the compact subset
\(C_{j+1}\cup T_j\) of \(\Int A\) to obtain a copy
\(T_{j+1}\) of \(H\) containing this subset in its
interior.
We thus obtain a sequence
\[
    T_1\subset\Int T_2\subset T_2
    \subset\Int T_3\subset\cdots,
    \qquad
    \bigcup_{j\geq1}T_j=\Int A.
\]
Each \(T_j\cong H\) carries \(\pi_1 A\) isomorphically, so every inclusion
in this sequence induces an isomorphism on \(\pi_1\).

Identify \(T_{j+1}\) with \(S^1\times D^3\).
Since the inclusion \(T_j\hookrightarrow T_{j+1}\)
induces an isomorphism on fundamental groups, the
core circle of \(T_j\) is freely homotopic to
\(S^1\times\{0\}\) after a suitable choice of orientation. By the circle isotopy and tubular neighborhood
results discussed preceding Lemma~\ref{lem:basis}, there is
an ambient isotopy of \(T_{j+1}\), fixed near its
boundary, carrying \(T_j\) onto \(S^1\times D_r^3\),
where \(D_r^3\) is a concentric ball of radius \(0<r<1\)
in \(D^3\).
Consequently,
\[
    T_{j+1}\setminus\Int T_j
    \cong S^1\times(D^3\setminus\Int D_r^3)
    \cong S^1\times S^2\times[0,1].
\]

Regard \(D^3\) as the unit ball in \(\R^3\), and
choose a diffeomorphism
\(f_1\colon T_1\to S^1\times D^3\).
Suppose inductively that we have constructed a
diffeomorphism
\[
    f_j\colon T_j\longrightarrow S^1\times(jD^3).
\]
Since \(T_{j+1}\setminus\Int T_j\cong
S^1\times S^2\times[0,1]\), we may extend \(f_j\)
over this region to a diffeomorphism
\[
    f_{j+1}\colon T_{j+1}\longrightarrow
    S^1\times((j+1)D^3).
\]
Indeed, we may choose the product coordinates on
\(T_{j+1}\setminus\Int T_j\) to agree near
\(\partial T_j\) with the collar coordinates
induced by \(f_j\), using the uniqueness of collars.
Since \(f_{j+1}|_{T_j}=f_j\), these diffeomorphisms
together define a diffeomorphism
\[
    \Int A=\bigcup_{j\geq1}T_j
    \longrightarrow S^1\times\R^3.
\]
This proves that \textup{(ii)} implies \textup{(iii)}.

Finally, suppose that \textup{(iii)} holds.
Using a collar of its boundary, we can embed \(A\) into
its own interior by a map inducing an isomorphism on
fundamental groups. Since \(\Int A\cong S^1\times\R^3
\cong\Int H\) and \(\Int H\) embeds in \(J_1\) inducing
an isomorphism on fundamental groups, we obtain an
essential embedding of \(A\) into \(J_1\).
This proves that \textup{(iii)} implies \textup{(i)}.
\end{proof}

\subsection*{Inverses under connected sum}

As an application of Theorem~\ref{thm:essential},
we characterize the smooth two-knots in \(S^4\)
that admit inverses under connected sum.
The connection with the preceding arguments is that
the exterior of a connected sum of two-knots can
be described using the gluing construction \(P\),
with boundary markings determined by the normal
coordinates of the knots.

\begin{theorem}\label{thm:unit}
A smooth two-knot \(K\subset S^4\) admits a smooth two-knot
\(K'\subset S^4\) for which \(K\csum K'\) is smoothly unknotted if and only if
\[
                       S^4\setminus K\cong S^1\times\R^3 .
\]
\end{theorem}

We use oriented connected sum. The criterion is independent of
the orientation of \(K\). For disk knots in \(D^4\), Salvatore and Turchin
\cite[\S2.4, after Corollary~2.4]{ST} observe that a unit must have
complement homotopy equivalent to a circle. Theorem~\ref{thm:unit}
rules out an inverse under \eqref{eq:companion}, as Ren~\cite{Ren}
anticipated for the example in~\cite{OAI}.

The forward implication also follows from Gompf's
observation that the standard plane is the only unit
under end sum of properly embedded planes in \(\R^4\)
\cite[\S2.2, after Proposition~2.3]{GompfProper}.
Indeed, puncturing a two-knot leaves its open complement
unchanged and turns connected sum into end sum.
It remains open whether every smooth two-knot admitting
an inverse is smoothly unknotted.

\begin{proof}
We first describe the exterior of a connected sum
of two-knots in terms of the gluing construction \(P\).
Consider two knots \(K_1\) and \(K_2\) with trivial
normal bundles in closed oriented \(4\)-manifolds,
and denote their exteriors by \(E_1\) and \(E_2\).
Choose orientations of the knots \(K_i\) and their
normal bundles compatible with the ambient orientations.
Choose identifications \(\nu K_i\cong D^2\times K_i\)
respecting these orientations and taking \(K_i\) to
\(\{0\}\times K_i\).
For each \(i\), choose an oriented coordinate disk
\(\Delta_i\subset K_i\) and consider the ball
\(D^2\times\Delta_i\) in \(\nu K_i\).
After rounding corners compatibly, we form the
connected sum by removing the interiors of these
balls and identifying their boundaries by the
restriction of
\[
    \id_{D^2}\times r,
    \qquad r(u,v)=(-u,v),
\]
where \(r\) is a reflection in the chosen oriented
coordinates on the disks \(\Delta_i\).
This identification reverses the orientations of
the boundary three-spheres and preserves the
meridian coordinate.
The faces \(D^2\times\partial\Delta_i\) are used to
join the normal neighborhoods of the knots, while
the faces \(S^1\times\Delta_i\) are used to join
their exteriors.

Choose a collar of the boundary of each exterior,
identified using the normal coordinates with
\(S^1\times S^2\times[0,1]\).
We may regard each \(S^2\times[0,1]\) as a \(3\)-ball
with the interior of a smaller ball removed.
The above gluing identifies the two collars along
\(S^1\times\Delta_i\), preserving the \(S^1\) coordinate.
Since gluing two \(3\)-balls along a boundary disk
gives a \(3\)-ball, the resulting base is a \(3\)-ball
with the interiors of two smaller balls removed.
By isotoping the two inner balls to the chosen balls
\(D_1^3\) and \(D_2^3\), respecting their coordinates,
we obtain an identification of the union of the
two collars with
\[
    S^1\times
    \bigl(D^3\setminus(\Int D_1^3\cup\Int D_2^3)\bigr).
\]
Thus the exterior of \(K_1\csum K_2\) is diffeomorphic
to \(P(E_1,E_2)\), with boundary markings determined
by the normal coordinates of the knots.

Now suppose that \(K\csum K'\) is smoothly unknotted
for some two-knot \(K'\subset S^4\).
Let \(E\) and \(E'\) denote the exteriors of \(K\)
and \(K'\), respectively.
By van Kampen's theorem and the preceding description,
we have
\[
    \pi_1 E*_{\Z}\pi_1 E'\cong\Z,
\]
where the amalgamation identifies the meridians of
the two knots.
Since each meridian has infinite order in the
corresponding knot group, the normal form theorem
for amalgamated free products implies that both
knot groups inject into \(\Z\).
Consequently, both groups are infinite cyclic and
are generated by their respective meridians.
In particular, the inclusion \(\partial E\hookrightarrow E\)
induces an isomorphism on fundamental groups.
By pushing \(E\) slightly into its own interior,
we obtain an essential embedding of \(E\) into
the exterior of \(K\csum K'\), which is diffeomorphic
to \(H\).
Since \(H\) embeds essentially into \(J_1\),
Theorem~\ref{thm:essential} implies that
\(\Int E\cong S^1\times\R^3\).

Conversely, suppose that
\(S^4\setminus K\cong S^1\times\R^3\).
Then \(\pi_1 E\cong\Z\) is generated by a meridian,
and the inclusion \(\partial E\hookrightarrow E\)
induces an isomorphism on fundamental groups.
By Theorem~\ref{thm:essential} and
Lemma~\ref{lem:partner}, there is a manifold \(B\)
and a choice of boundary markings for \(E\) and \(B\)
such that \(P(E,B)\cong H\).

We first show that the marking of \(E\) can be chosen
to agree with the one determined by the normal
coordinates of \(K\).
Let \(\mu\) denote the marking given by
Lemma~\ref{lem:partner} and let \(\mu_0\) denote
the desired marking.
Consider the manifold
\[
    Q=S^1\times
    \bigl(D^3\setminus(\Int D_1^3\cup\Int D_2^3)\bigr)
\]
used in the construction of \(P(E,B)\).
It suffices to find a diffeomorphism of \(Q\) whose
restriction to the boundary component corresponding
to \(E\) is \(\mu_0\circ\mu^{-1}\), in the chosen
coordinates, and which preserves the other two
boundary components setwise.
Indeed, such a diffeomorphism allows us to change
the marking of \(E\) to \(\mu_0\), while adjusting
the marking of \(B\) and preserving the diffeomorphism
type of \(P(E,B)\).

To construct this diffeomorphism, first attach
\(S^1\times D_2^3\) to \(Q\) along
\(S^1\times\partial D_2^3\) by the identity map.
Then attach another copy of \(S^1\times D^3\)
along \(S^1\times\partial D^3\), also by the identity
map.
The resulting manifold is diffeomorphic to
\[
    S^1\times(S^3\setminus\Int D_1^3)\cong H.
\]
By the extension result for diffeomorphisms of
\(\partial H\), the desired boundary diffeomorphism
extends over this manifold.
By the circle isotopy and tubular neighborhood
results preceding Lemma~\ref{lem:basis}, we may
isotope the extension, keeping it fixed near the
boundary, so that it preserves each attached copy
of \(H\) setwise.
Its restriction to \(Q\) is then the required
diffeomorphism.

With this choice of markings, attach \(D^2\times S^2\)
to \(B\) using its boundary marking.
Let \(M\) denote the resulting closed smooth
\(4\)-manifold and let \(K'=\{0\}\times S^2\)
in the attached \(D^2\times S^2\).
Orient \(K'\) by the second factor and \(M\) by
extending the product orientation of \(D^2\times S^2\).
By construction, the normal coordinates of \(K'\)
induce the chosen boundary marking of \(B\).
The exterior of \(K\csum K'\) in \(S^4\csum M\)
is then diffeomorphic to \(P(E,B)\cong H\).

Since the exterior of \(K\csum K'\) is diffeomorphic
to \(H\), there is a boundary diffeomorphism \(g\)
such that
\[
    (S^4\csum M,K\csum K')
    \cong
    \bigl(H\cup_g(D^2\times S^2),\{0\}\times S^2\bigr).
\]
Since every diffeomorphism of \(\partial H\) extends
over \(H\), we may replace \(g\) by the identity map
on \(S^1\times S^2\) without modifying the attached
\(D^2\times S^2\).
We thus obtain
\[
    (S^1\times D^3)\cup_{\id}(D^2\times S^2)
    =\partial(D^2\times D^3)\cong S^4,
\]
in which \(\{0\}\times S^2\) is the standard
unknotted sphere.

It follows that \(S^4\csum M\cong S^4\) and that
\(K\csum K'\) bounds a smoothly embedded \(3\)-ball.
Since \(S^4\csum M\cong M\), we conclude that
\(M\cong S^4\).
Choosing an orientation-preserving diffeomorphism
\(M\to S^4\), we may regard \(K'\) as a two-knot
in \(S^4\) such that \(K\csum K'\) is smoothly unknotted.
\end{proof}

\section{From a two-knot to a link}\label{sec:axis}
We begin by showing how the ordinary surgery manifold
determines whether a sphere link with a free meridian
basis is smoothly ambiently isotopic to the unlink. For a smooth link \(L\) of \(m\) spheres in \(S^4\) write
\[
 X_L=S^4\setminus\Int\nu L,\qquad X_L^\circ=\Int X_L,\qquad
 Y_L=X_L\ \cup_{\partial X_L}\ \bigsqcup_{i=1}^m H .
\]
Since each component of \(L\) has self-intersection zero
in \(S^4\), its normal bundle is trivial.
Using normal coordinates on its tubular neighborhood,
we attach the corresponding copy of \(H\) by the map
\(S^1\times S^2\to S^2\times S^1\) given by
\((z,p)\mapsto(p,z)\).
As explained in the introduction, \(X_L^\circ\) is
diffeomorphic to the open complement \(S^4\setminus L\).
The inclusion \(X_L^\circ\hookrightarrow X_L\) is a
homotopy equivalence. Moreover, since the inclusion
\(\partial H\hookrightarrow H\) induces an isomorphism
on fundamental groups, van Kampen's theorem shows that
the inclusion \(X_L\hookrightarrow Y_L\) also induces
an isomorphism on fundamental groups.

Since every diffeomorphism of \(\partial H\) extends
over \(H\), the diffeomorphism type of \(Y_L\) is
independent of the gluing maps.
Consequently, if a diffeomorphism of \(S^4\) carries
one sphere link to another, their compact exteriors,
open complements and ordinary surgery manifolds
are respectively diffeomorphic.

The compact exterior of a single unknotted sphere is
diffeomorphic to \(H\). Since the components of \(U_m\)
lie in disjoint \(4\)-balls, its compact exterior \(V_m\)
is the \emph{interior} connected sum of \(m\) copies of \(H\).
In particular, \(V_m\) has \(m\) boundary components,
and its fundamental group is freely generated by suitably
based meridians \(x_1,\ldots,x_m\).
Ordinary surgery on \(U_m\) replaces each copy of \(H\)
in this connected sum by its double \(S^1\times S^3\).
Hence \(Y_{U_m}\cong J_m\).

To show that a sphere link is smoothly ambiently isotopic
to the unlink, it suffices to find pairwise disjoint
smoothly embedded \(3\)-balls bounded by its components.
Indeed, we can simultaneously shrink the spheres inside
their spanning balls to small standard spheres in disjoint
coordinate neighborhoods.

\begin{proposition}[Recognition by surgery]
\label{prop:recognition}
Let \(L\) be a smooth link of \(m\) spheres in \(S^4\).
Suppose that \(\pi_1 X_L\) is freely generated by a choice
of one based meridian for each component of \(L\).
Then \(L\) is smoothly ambiently isotopic to \(U_m\)
if and only if \(Y_L\cong J_m\).

Moreover, if \(Y_L\cong J_m\csum\Sigma\) for a smooth
homotopy \(4\)-sphere \(\Sigma\), then \(\Sigma\cong S^4\)
and \(L\) is smoothly ambiently isotopic to \(U_m\).
\end{proposition}

\begin{proof}
If \(L\) is smoothly ambiently isotopic to \(U_m\),
then \(Y_L\cong Y_{U_m}\cong J_m\). Now suppose that \(Y_L\cong J_m\csum\Sigma\).
Recall that \(Y_L\) is obtained from \(X_L\) by attaching
a copy of \(H\) to each boundary component.
The core circles \(S^1\times\{0\}\) of these copies of \(H\)
represent the elements of the given free basis of
\(\pi_1 Y_L\), up to conjugacy and inversion. Performing surgery on these circles with the original
product framings recovers \(S^4\), with the components
of \(L\) as the belt spheres of the surgeries.
On the other hand, Lemma~\ref{lem:basis} shows that the
resulting manifold is diffeomorphic to \(\Sigma\) and
that the belt spheres bound pairwise disjoint smoothly
embedded \(3\)-balls.
Consequently, \(\Sigma\cong S^4\) and \(L\) is smoothly
ambiently isotopic to \(U_m\).
Taking \(\Sigma=S^4\) also proves the converse of the
first assertion.
\end{proof}

For a single two-knot, the preceding surgery criterion
is due to Bais et al.~\cite[Theorem~E]{Bais}.
In this case, the assumption \(Y_K\cong S^1\times S^3\)
already implies that the knot group is infinite cyclic
and is generated by a meridian.
For links with more than one component, however, the
meridians normally generate the link group but need not
form a free basis, even when the link group is free.
This explains the additional hypothesis in
Proposition~\ref{prop:recognition}.

\subsection*{The axis}

Given an element \(w\in F_m=\pi_1 V_m\), we choose
an oriented embedded circle \(\gamma\subset\Int V_m\)
representing \(w\). Such a circle exists by general
position. Let \(T\) be a closed tubular neighborhood
of \(\gamma\) contained in \(\Int V_m\).
Since \(\gamma\) is smoothly unknotted in \(S^4\), we have
\[
    S^4\setminus\Int T\cong S^2\times D^2.
\]
Choose an orientation-preserving diffeomorphism
\[
    f\colon S^4\setminus\Int T\longrightarrow\nu K.
\]
The image \(L_w=f(U_m)\) is called a \emph{satellite link}
of \(K\) with axis \(\gamma\).
Although the construction involves choices of \(\gamma\)
and \(f\), our results hold for any such choices.
We therefore suppress these choices in the notation \(L_w\).

Kanenobu~\cite[\S2]{Kanenobu} described this construction
for knots in the PL category and computed the satellite
group as an amalgamated product.
He later used iterated commutators of meridians of an
unlink as axis words to construct links with prescribed
Brunnian properties~\cite{KanenobuLinks}.

For convenience, we write \(X_w=X_{L_w}\) and
\(Y_w=Y_{L_w}\).
Since \(L_w=f(U_m)\) is contained in the interior of
\(\nu K\), we may choose its tubular neighborhood to be
\(f(\nu U_m)\).
Using the decomposition \(S^4=\nu K\cup E\), we obtain
\[
    X_w=(\nu K\setminus\Int\nu L_w)\cup E.
\]
The diffeomorphism \(f\) identifies
\(V_m\setminus\Int T\) with
\(\nu K\setminus\Int\nu L_w\).
Thus \(X_w\) is obtained from \(V_m\) by removing the
interior of \(T\) and attaching \(E\) along its boundary.

Since ordinary surgery takes place away from \(T\)
and \(Y_{U_m}\cong J_m\), we have
\begin{equation}\label{eq:replace}
    \begin{aligned}
        X_w &\cong (V_m\setminus\Int T)\cup_{\partial T} E,\\
        Y_w &\cong (J_m\setminus\Int T)\cup_{\partial T} E.
    \end{aligned}
\end{equation}
In both cases, the gluing map
\(\partial E\to\partial T\) is the restriction of \(f^{-1}\).
In particular, \(E\) is contained in the interior of \(X_w\).

\begin{proposition}\label{prop:top}
If \(\pi_1 E\cong\Z\), then \(L_w\) is topologically ambiently isotopic
to \(U_m\), and its compact exterior, open complement and ordinary
surgery manifold are homeomorphic to the respective unlink models.
In the common meridian basis,
\begin{equation}\label{eq:essential-image}
 \pi_1 X_w\cong F_m,\qquad
 \operatorname{im}(\pi_1 E\longrightarrow\pi_1 X_w)=\langle w\rangle
 \quad\text{up to conjugacy}.
\end{equation}
Conversely, for \(w\ne1\), freeness of \(\pi_1 X_w\) implies
\(\pi_1 E\cong\Z\).
\end{proposition}
\begin{proof}
By Alexander duality, \(H_1(E)\cong\Z\) is generated
by a meridian of \(K\). Since \(\pi_1 E\) is cyclic,
the inclusion \(\partial E\hookrightarrow E\) induces
an isomorphism on fundamental groups. Similarly, the
inclusion \(\partial T\hookrightarrow T\) induces an
isomorphism on fundamental groups.

By general position, loops and homotopies between loops
in \(V_m\) can be chosen to avoid \(\gamma\).
Thus the inclusion \(V_m\setminus\Int T\hookrightarrow V_m\)
induces an isomorphism on fundamental groups.
Applying van Kampen's theorem to the decomposition
of \(X_w\) in \eqref{eq:replace}, we obtain
\[
    \pi_1 X_w\cong\pi_1 V_m=F_m.
\]
Under this identification, a meridian of \(K\) corresponds
to a parallel copy of \(\gamma\) in \(\partial T\).
Since \(\gamma\) represents \(w\), the image of a generator
of \(\pi_1 E\) in \(F_m\) is \(w\), up to conjugacy
and inversion. This proves \eqref{eq:essential-image}.

Conversely, suppose that \(w\ne1\) and that \(\pi_1 X_w\)
is free. Since a meridian of \(K\) generates
\(H_1(E)\cong\Z\), it has infinite order in \(\pi_1 E\).
Moreover, \(w\) has infinite order in \(F_m\), since
free groups are torsion-free.
By van Kampen's theorem, we have
\[
    \pi_1 X_w\cong F_m*_{\Z}\pi_1 E,
\]
where the amalgamation identifies \(w\) with a meridian
of \(K\), up to conjugacy and inversion.
Since both homomorphisms from \(\Z\) are injective,
the natural homomorphism \(\pi_1 E\to\pi_1 X_w\)
is also injective.
By the Nielsen--Schreier theorem, \(\pi_1 E\) is therefore
free. Since its abelianization is \(\Z\), we conclude
that \(\pi_1 E\cong\Z\).

Now suppose again that \(\pi_1 E\cong\Z\).
We first construct a homeomorphism \(E\to T\) whose
restriction to the boundary agrees with the gluing map
\[
    \varphi:=f^{-1}|_{\partial E}\colon
    \partial E\longrightarrow\partial T.
\]
By Freedman and Quinn's unknotting theorem
\cite[Theorem~11.7A, pp.~209--210]{FQ}, \(K\) is
topologically unknotted.
Hence its open complement, and therefore \(E\), is
homotopy equivalent to \(S^1\).

Since the inclusions \(\partial E\hookrightarrow E\)
and \(\partial T\hookrightarrow T\) induce isomorphisms
on fundamental groups, the map \(\varphi\) determines
an isomorphism \(\pi_1 E\to\pi_1 T\).
As both \(E\) and \(T\) are homotopy equivalent to \(S^1\),
there exists a homotopy equivalence \(h_0\colon E\to T\)
inducing this isomorphism.
Since \(T\) is a \(K(\Z,1)\), the restriction of \(h_0\)
to \(\partial E\) is homotopic to \(\varphi\) as a map
into \(T\).
Using a collar of \(\partial E\), we may therefore
homotope \(h_0\) so that its restriction to \(\partial E\)
is precisely \(\varphi\).
By Freedman and Quinn's relative rigidity theorem
\cite[\S11.5, p.~205]{FQ}, there is a homeomorphism
\[
    h\colon E\longrightarrow T
\]
whose restriction to \(\partial E\) is \(\varphi\).

Since \(h\) and \(f^{-1}\) agree on \(\partial E\),
they together define a homeomorphism
\[
    \Phi\colon S^4=\nu K\cup E
    \longrightarrow
    (S^4\setminus\Int T)\cup T=S^4
\]
carrying \(L_w\) to \(U_m\).
Moreover, \(\Phi\) carries the chosen tubular
neighborhoods of \(L_w\) diffeomorphically to those
of \(U_m\).
It therefore induces homeomorphisms between the
corresponding compact exteriors and open complements,
and extends over the copies of \(H\) attached in
ordinary surgery.

It remains to show that \(L_w\) is topologically
ambiently isotopic to \(U_m\).
Choose a small standard closed \(4\)-ball
\(B\subset\Int\nu K\).
Since \(\Phi\) agrees with \(f^{-1}\) on \(\nu K\),
both the inclusion \(B\hookrightarrow S^4\) and
the restriction \(\Phi|_B\colon B\hookrightarrow S^4\)
are orientation-preserving smooth embeddings.
Hence there is a smooth ambient isotopy \(\psi_t\)
of \(S^4\), starting at the identity, such that
\(\psi_1\circ\Phi|_B=\id_B\).

The homeomorphism \(\psi_1\circ\Phi\) thus fixes
\(B\) pointwise, and its restriction to the
complementary \(4\)-ball \(S^4\setminus\Int B\)
fixes the boundary pointwise.
By the Alexander trick, this restriction is
topologically isotopic to the identity relative
to the boundary.
Extending the isotopy by the identity on \(B\),
we conclude that \(\psi_1\circ\Phi\) is topologically
isotopic to the identity.
Since \(\psi_1\) is smoothly isotopic to the identity,
so is \(\Phi\) topologically.
As \(\Phi(L_w)=U_m\), it follows that \(L_w\) is
topologically ambiently isotopic to \(U_m\).
\end{proof}

\subsection*{Deleting components}

Let \(L'\) be a nonempty sublink of \(L_w\), and let
\(U'=f^{-1}(L')\) be the corresponding sublink of \(U_m\).
The axis \(\gamma\) is still contained in the complement
of \(U'\).
Since the meridians of the deleted components become
nullhomotopic in this complement, the element represented
by \(\gamma\) is obtained from \(w\) by setting these
meridians equal to \(1\).
We denote the resulting word by \(w'\).

\begin{proposition}\label{prop:criterion}
Let \(L'\) be a nonempty sublink of \(L_w\), and let
\(w'\) be the corresponding word defined above.
Then the following hold.
\begin{enumerate}
    \item If \(w'=1\), then \(L'\) is smoothly ambiently
    isotopic to an unlink for any two-knot \(K\).
    \item If \(w'\ne1\) and \(K\) satisfies
    \eqref{eq:companion}, then none of the manifolds
    \(X_{L'}\), \(X_{L'}^\circ\) and \(Y_{L'}\)
    admits a smooth \(\pi_1\)-injective embedding
    into \(J_s\) for any \(s\geq 0\).
\end{enumerate}
\end{proposition}

\begin{proof}
Suppose first that \(w'=1\).
Since \(U'\) is a sublink of the unlink \(U_m\),
its components bound pairwise disjoint smoothly embedded
\(3\)-balls. Choose a small closed \(4\)-ball \(D\subset S^4\)
disjoint from these spanning balls.

Since \(w'=1\), the axis \(\gamma\) is nullhomotopic in
\(S^4\setminus U'\) and is therefore freely homotopic
to a small circle in \(\Int D\).
Recall from Section~\ref{sec:essential} that freely homotopic
embedded circles in a smooth four-manifold are smoothly
ambiently isotopic.
Together with the uniqueness of tubular neighborhoods,
this gives a diffeomorphism
\[
    \psi\colon S^4\longrightarrow S^4
\]
fixing \(U'\) pointwise and satisfying
\(\psi(T)\subset\Int D\).

By our choice of \(D\), the tubular neighborhood
\(\psi(T)\) is disjoint from the spanning balls of \(U'\).
Applying \(\psi^{-1}\) to these balls gives pairwise
disjoint smooth spanning balls for \(U'\) that are
disjoint from \(T\).
Since these balls are contained in the domain of \(f\),
their images under \(f\) are pairwise disjoint smooth
spanning balls for \(L'=f(U')\).
Hence \(L'\) is smoothly ambiently isotopic to an unlink.

Now suppose that \(w'\ne1\) and that \(K\) satisfies
\eqref{eq:companion}.
Applying \eqref{eq:essential-image} to \(L'=f(U')\)
with axis word \(w'\), we see that the inclusion
\(E\hookrightarrow X_{L'}\) is an essential embedding.
Since \(E\) is contained in \(X_{L'}^\circ\) and both
inclusions
\[
    X_{L'}^\circ\hookrightarrow X_{L'}
    \hookrightarrow Y_{L'}
\]
induce isomorphisms on fundamental groups, the embeddings
of \(E\) into \(X_{L'}^\circ\) and \(Y_{L'}\) are also
essential.

If any of these three manifolds admitted a smooth
\(\pi_1\)-injective embedding into \(J_s\) for some
\(s\geq 0\), then we would obtain an essential embedding
of \(E\) into \(J_s\) by composition.
Theorem~\ref{thm:essential} would then imply that
\(\Int E\cong S^1\times\R^3\), contradicting
\eqref{eq:companion}.
\end{proof}

Let \(r\) be the number of components of \(L'\).
Recall that the compact exterior, open complement and
ordinary surgery manifold of \(U_r\) are diffeomorphic
to \(V_r\), \(\Int V_r\) and \(J_r\), respectively.
The inclusions
\[
    \Int V_r\hookrightarrow V_r\hookrightarrow J_r
\]
induce isomorphisms on fundamental groups.
Thus, if \(w'\ne1\) and \(K\) satisfies
\eqref{eq:companion}, Proposition~\ref{prop:criterion}
implies that
\[
    X_{L'}\ncong V_r,\qquad
    X_{L'}^\circ\ncong\Int V_r,\qquad
    Y_{L'}\ncong J_r.
\]
In particular, no diffeomorphism of \(S^4\) carries
\(L'\) to \(U_r\).

For the full link \(L_w\), suppose that \(w\ne1\)
and \(K\) satisfies \eqref{eq:companion}.
By Proposition~\ref{prop:top}, the fundamental group
of \(X_w\) is freely generated by meridians.
If \(Y_w\cong J_m\csum\Sigma\) for some smooth
homotopy \(4\)-sphere \(\Sigma\),
Proposition~\ref{prop:recognition} would imply that
\(L_w\) is smoothly ambiently isotopic to \(U_m\),
contradicting the preceding conclusion.
Hence \(Y_w\ncong J_m\csum\Sigma\) for any smooth
homotopy \(4\)-sphere \(\Sigma\).
In particular, \(Y_w\) is not diffeomorphic to any of
the smoothings of \(J_m\) considered by Akhmedov and
Park~\cite[Corollary~5]{AP}.

\begin{proof}[Proof of Theorem~\ref{thm:A}]
By Proposition~\ref{prop:top}, \(L_w\) is topologically
ambiently isotopic to \(U_m\), its fundamental group is
freely generated by meridians, and its compact exterior,
open complement and ordinary surgery manifold are
homeomorphic to the corresponding manifolds for \(U_m\).

By assumption, deleting any component of \(L_w\) makes
the corresponding axis word trivial.
Proposition~\ref{prop:criterion} therefore implies that
every proper sublink of \(L_w\) is smoothly ambiently
isotopic to an unlink.
Since \(w\ne1\), the same proposition implies that
\[
    X_w\ncong V_m,\qquad
    X_w^\circ\ncong\Int V_m,\qquad
    Y_w\ncong J_m.
\]
In particular, no diffeomorphism of \(S^4\) carries
\(L_w\) to \(U_m\).
Hence \(L_w\) is exotic Brunnian.
\end{proof}

\begin{corollary}\label{cor:finite}
Suppose that \(K\) satisfies \eqref{eq:companion}
and that \(w\ne1\).
Let \(M\) be one of the manifolds
\(X_w^\circ\), \(X_w\) and \(Y_w\), and let
\(q\colon\widetilde M\to M\) be a connected finite cover.
If some component of \(q^{-1}(E)\) maps diffeomorphically
onto \(E\) under \(q\), then \(\widetilde M\) admits no
smooth \(\pi_1\)-injective embedding into \(J_s\)
for any \(s\geq0\).

If, in addition, every connected finite cover of
\(\Int E\) is nondiffeomorphic to \(S^1\times\R^3\),
then the same conclusion holds for every connected
finite cover of \(M\).
\end{corollary}

\begin{proof}
Let \(\widetilde E\) be a component of \(q^{-1}(E)\).
The restriction of \(q\) to \(\widetilde E\) is a
connected finite cover of \(E\).
Since the inclusion \(\partial E\hookrightarrow E\)
induces an isomorphism on fundamental groups,
the boundary of \(\widetilde E\) is connected,
is diffeomorphic to \(S^1\times S^2\), and its
inclusion into \(\widetilde E\) induces an isomorphism
on fundamental groups.

By \eqref{eq:essential-image}, the inclusion
\(E\hookrightarrow M\) is essential.
Since \(\pi_1 E\cong\Z\) and \(\pi_1 M\) is free,
this inclusion is also \(\pi_1\)-injective.
It follows that the inclusion
\(\widetilde E\hookrightarrow\widetilde M\)
is \(\pi_1\)-injective.

If \(\widetilde E\) maps diffeomorphically onto \(E\),
then \eqref{eq:companion} implies that
\(\Int\widetilde E\ncong S^1\times\R^3\).
Under the additional hypothesis in the second assertion,
this holds for every component \(\widetilde E\) of
\(q^{-1}(E)\).

In either case, a smooth \(\pi_1\)-injective embedding
of \(\widetilde M\) into \(J_s\) would give an essential
embedding of \(\widetilde E\) into \(J_s\).
By Theorem~\ref{thm:essential}, this would imply that
\(\Int\widetilde E\cong S^1\times\R^3\),
a contradiction.
\end{proof}

Recall that the inclusions
\[
    \Int V_m\hookrightarrow V_m\hookrightarrow J_m
\]
induce isomorphisms on fundamental groups.
Thus every connected finite cover of \(\Int V_m\)
or \(V_m\) admits a \(\pi_1\)-injective embedding
into the corresponding connected finite cover of \(J_m\).
By Lemma~\ref{lem:basis}, every such cover of \(J_m\)
is diffeomorphic to some \(J_s\).
Consequently, under the hypotheses of
Corollary~\ref{cor:finite}, the finite covers of the
satellite manifolds are not diffeomorphic to any
connected finite covers of the corresponding
unlink manifolds.

The additional hypothesis in Corollary~\ref{cor:finite}
is asserted in \cite[Theorem~1.2]{OAI}.
However, if \(w\) belongs to the commutator subgroup
of \(F_m\), then its image under every homomorphism
from \(F_m\) to an abelian group is trivial.
Hence every component of the preimage of \(E\)
in a finite abelian cover of \(M\) maps
diffeomorphically onto \(E\).
For such covers, the additional hypothesis is unnecessary.

\section{Covering links and cyclic surgery}\label{sec:cyclic}

In this section, we prove Theorem~\ref{thm:B}.
For \(m\geq2\) and a tuple \(\p=(p_1,\ldots,p_m)\)
of positive integers, let \(w=w_{\p}\) be the nested
commutator defined in \eqref{eq:word}.
Under the assumption \eqref{eq:companion},
Theorem~\ref{thm:A} shows that each such word gives
rise to an exotic Brunnian link \(L_w\).
Our aim is to show that the exponents \(p_1,\ldots,p_m\)
can be recovered, up to permutation, from the
diffeomorphism type of any one of \(X_w\),
\(X_w^\circ\) and \(Y_w\).

We begin by studying cyclic covers of \(S^4\)
branched over a single component of \(L_w\).

\subsection*{Branching over one component}

Let \(L_i\) denote the \(i\)th component of \(L_w\).
By Proposition~\ref{prop:criterion}, \(L_i\) is smoothly
ambiently isotopic to the unknot.
In particular, its compact exterior \(X_{L_i}\) is
diffeomorphic to \(H=S^1\times D^3\).

For an integer \(d\geq2\), consider the connected
\(d\)-fold cyclic cover of \(X_{L_i}\).
Using the normal coordinates on \(\nu L_i\cong S^2\times D^2\)
induced by \(f\) from those of the corresponding component
of \(U_m\), we extend this covering over \(\nu L_i\)
by the map
\[
    S^2\times D^2\longrightarrow S^2\times D^2,
    \qquad (p,z)\longmapsto(p,z^d).
\]
This gives a \(d\)-fold cyclic branched covering
\[
    q_{i,d}\colon M_{i,d}\longrightarrow S^4
\]
with branch set \(L_i\).
Since the connected \(d\)-fold cover of \(H\) is
again diffeomorphic to \(H\), attaching \(S^2\times D^2\)
along its boundary gives \(M_{i,d}\cong S^4\).

Let
\[
    \Lambda_{i,d}:=q_{i,d}^{-1}(L_w\setminus L_i).
\]
Since each component of \(L_w\setminus L_i\) is
simply connected, its preimage consists of \(d\)
disjoint spheres. Thus \(\Lambda_{i,d}\) is a link
of \(d(m-1)\) spheres in \(M_{i,d}\cong S^4\).

Suppose that \(\pi_1 E\cong\Z\), so that
\(\pi_1 X_w\cong F_m\) by Proposition~\ref{prop:top}.
Write \(C_d=\Z/d\Z\) and define a surjective homomorphism
\[
    \chi_i\colon F_m\longrightarrow C_d
\]
by \(\chi_i(x_i)=1\) and \(\chi_i(x_j)=0\) for
\(j\ne i\).
The restriction of \(q_{i,d}\) over \(X_w\) is the
connected covering corresponding to \(\ker\chi_i\).

\begin{proposition}\label{prop:coverlink}
Suppose that \(\pi_1 E\cong\Z\).
Then \(\Lambda_{i,d}\) is topologically ambiently isotopic
to the \(d(m-1)\)-component unlink, and the fundamental
group of its complement is freely generated by a choice
of one based meridian for each component.

Under the stronger assumption \eqref{eq:companion},
the following also hold.
\begin{enumerate}
    \item The link \(\Lambda_{i,d}\) is smoothly ambiently
    isotopic to the unlink if and only if \(d\) divides \(p_i\).

\item If \(m=2\) and \(d\) does not divide \(p_i\),
then each component \(K'\) of \(\Lambda_{i,d}\)
is topologically unknotted but smoothly knotted.
Moreover,
\[
    \pi_1(S^4\setminus K')\cong\Z,\qquad
    S^4\setminus K'\ncong S^1\times\R^3.
\]
\end{enumerate}
\end{proposition}

\begin{proof}
Recall that the restriction of \(q_{i,d}\) over \(X_w\)
is the connected covering corresponding to
\(\ker\chi_i\).
Using \(1,x_i,\ldots,x_i^{d-1}\) as coset representatives,
we obtain the following free basis of \(\ker\chi_i\):
\[
    x_i^d,\qquad x_i^j x_k x_i^{-j}
    \quad (0\leq j<d,\ k\ne i).
\]
The compact exterior of \(\Lambda_{i,d}\) is obtained
from this cover of \(X_w\) by attaching \(S^2\times D^2\)
along the boundary component lying over \(L_i\).
By van Kampen's theorem, this introduces the relation
\(x_i^d=1\). Thus the fundamental group of the exterior
of \(\Lambda_{i,d}\) is freely generated by
\[
    x_i^j x_k x_i^{-j}
    \quad (0\leq j<d,\ k\ne i),
\]
which are based meridians of its components.

Since the coset representatives \(x_i^j\) commute with
\(x_i^d\), the normal closure of \(x_i^d\) in
\(\ker\chi_i\) coincides with its normal closure in \(F_m\).
Consequently, the fundamental group of the exterior
of \(\Lambda_{i,d}\) embeds into
\begin{equation}\label{eq:onefactor}
    F_m/\NN{x_i^d}\cong C_d*F_{m-1},
\end{equation}
where \(\NN{x_i^d}\) denotes the normal closure
of \(x_i^d\) in \(F_m\).

We next describe \(\Lambda_{i,d}\) geometrically.
Consider the \(d\)-fold cyclic cover of \(S^4\)
branched over the \(i\)th component of \(U_m\).
The spanning balls of the remaining components of
\(U_m\) lift to pairwise disjoint smooth \(3\)-balls.
Hence the preimage of these components is an unlink,
which we denote by \(U\).

Since \(w\) belongs to the commutator subgroup of \(F_m\),
we have \(\chi_i(w)=0\).
Therefore, the tubular neighborhood \(T\) of the axis
has \(d\) disjoint lifts, each of which maps
diffeomorphically onto \(T\) under the covering map.
Similarly, each component of the preimage of \(E\)
in the cover of \(X_w\) maps diffeomorphically onto \(E\).
It follows from \eqref{eq:replace} that the ambient
\(4\)-sphere containing \(\Lambda_{i,d}\) is obtained
from the ambient \(4\)-sphere containing \(U\) by
replacing the \(d\) lifts of \(T\) with copies of \(E\).

Recall from the proof of Proposition~\ref{prop:top}
that there is a homeomorphism \(E\to T\) agreeing
with the prescribed gluing map on the boundary.
Applying this homeomorphism to each copy of \(E\)
gives a homeomorphism between the two ambient
\(4\)-spheres carrying \(\Lambda_{i,d}\) to \(U\).
Since this homeomorphism is a diffeomorphism on the
complement of the inserted copies of \(E\),
the same argument using the Alexander trick as in
the proof of Proposition~\ref{prop:top} shows that
\(\Lambda_{i,d}\) is topologically ambiently isotopic
to the unlink.

Now suppose that \(K\) satisfies \eqref{eq:companion}.
We prove the first assertion.
Under the identification in \eqref{eq:onefactor},
the \(d\) lifts of the axis represent the elements
\[
    x_i^j w x_i^{-j},\qquad 0\leq j<d,
\]
up to conjugacy.

If \(d\mid p_i\), then \(x_i^{p_i}=1\) in
\(C_d*F_{m-1}\), and hence \(w=1\) in this group.
Consequently, all the lifted axes are nullhomotopic
in the complement of \(U\).
As in the proof of Proposition~\ref{prop:criterion},
we may simultaneously isotope their tubular
neighborhoods away from the spanning balls of \(U\),
while fixing \(U\) pointwise.
Applying the inverse of the resulting diffeomorphism
to the spanning balls gives a new collection of
pairwise disjoint spanning balls for \(U\) that
are disjoint from all the lifted tubular neighborhoods.
These balls therefore remain in the ambient manifold
after the tubular neighborhoods are replaced by
copies of \(E\).
Thus the components of \(\Lambda_{i,d}\) bound
pairwise disjoint smoothly embedded \(3\)-balls,
so \(\Lambda_{i,d}\) is smoothly ambiently isotopic
to the unlink.

Conversely, suppose that \(d\nmid p_i\).
Then \(x_i^{p_i}\) is nontrivial in \(C_d\), and
\(x_k^{p_k}\) is nontrivial for every \(k\ne i\).
By the normal form theorem for free products,
the nested commutator \(w\) is nontrivial in
\(C_d*F_{m-1}\).
In particular, every lifted axis represents
a nontrivial element of the fundamental group
of the complement of \(U\).

As in the proof of \eqref{eq:essential-image},
the inclusion of each inserted copy of \(E\)
into the exterior of \(\Lambda_{i,d}\) is therefore
an essential embedding.
If \(\Lambda_{i,d}\) were smoothly ambiently isotopic
to the unlink, we would obtain an essential embedding
of \(E\) into \(J_{d(m-1)}\).
By Theorem~\ref{thm:essential}, this would imply that
\(\Int E\cong S^1\times\R^3\), contradicting
\eqref{eq:companion}.
This proves the first assertion.

Finally, suppose that \(m=2\) and \(d\nmid p_i\).
Write \(a=x_i\), and let \(b\) be the meridian of the
other component of \(L_w\).
Let \(p\) and \(q\) be the exponents corresponding
to \(a\) and \(b\), respectively.
Then \(w\) is either \([a^p,b^q]\) or its inverse,
depending on which component is the branch set.

For \(0\leq j<d\), write
\[
    b_j=a^jba^{-j},
\]
where the indices are taken modulo \(d\).
These elements are meridians of the \(d\) components
of \(\Lambda_{i,d}\).
The lift of \([a^p,b^q]\) corresponding to the coset
representative \(a^j\) represents
\begin{equation}\label{eq:sheet}
    b_{j+p}^{\,q}b_j^{-q}.
\end{equation}

Let \(K'\) be the component of \(\Lambda_{i,d}\)
with meridian \(b_j\).
Deleting all the other components amounts to setting
\(b_k=1\) for every \(k\ne j\).
Since \(d\nmid p\), the indices \(j+p\) and \(j\)
are distinct modulo \(d\).
Thus the word in \eqref{eq:sheet} becomes \(b_j^{-q}\),
which is nontrivial in the infinite cyclic group
generated by \(b_j\).
If \(w\) is the inverse commutator, we instead
obtain \(b_j^q\).

Consequently, at least one copy of \(E\) is
essentially embedded in the open complement of \(K'\).
By Theorem~\ref{thm:essential} and
\eqref{eq:companion}, this open complement cannot
be diffeomorphic to \(S^1\times\R^3\).
Moreover, since \(\Lambda_{i,d}\) is topologically
ambiently isotopic to the unlink, \(K'\) is
topologically ambiently isotopic to the unknot
and its knot group is infinite cyclic.
This proves the second assertion. In particular, \(K'\) is not smoothly ambiently
isotopic to the unknot.
\end{proof}

\begin{figure}[htbp]
\centering
\begin{tikzpicture}[x=1pt,y=1pt,font=\small,line width=.68pt,
    directed/.style={postaction={decorate},
      decoration={markings, mark=at position .5 with
      {\arrow{Stealth[length=5.4pt,width=4.3pt]}}}},
    vertex/.style={fill=black,circle,inner sep=1.55pt}]

    \coordinate (l) at (0,0);
    \coordinate (r) at (75,0);

    \fill[black!10]
        (l) .. controls (20,25) and (55,25) .. (r)
            .. controls (55,-25) and (20,-25) .. cycle;

    \draw[directed]
        (l) .. controls (20,25) and (55,25) ..
        node[above=2pt] {\(a\)} (r);

    \draw[directed]
        (r) .. controls (55,-25) and (20,-25) ..
        node[below=2pt] {\(a\)} (l);

    \draw[directed]
        (l) .. controls (-36,35) and (-36,-35) ..
        node[left=3pt] {\(b_0\)} (l);

    \draw[directed]
        (r) .. controls (111,-35) and (111,35) ..
        node[right=3pt] {\(b_1\)} (r);

    \node[vertex,label=below:{$0$}] at (l) {};
    \node[vertex,label=below:{$1$}] at (r) {};

\end{tikzpicture}
\caption{The double cover of the wedge of two circles
corresponding to the homomorphism sending \(a\) to \(1\)
and \(b\) to \(0\) in \(C_2\).
The shaded cycle represents \(a^2\), which becomes
trivial after attaching \(S^2\times D^2\) over the branch
component.
The lift of \([a,b]\) starting at vertex \(0\) then
represents \(b_1b_0^{-1}\).}
\label{fig:two}
\end{figure}
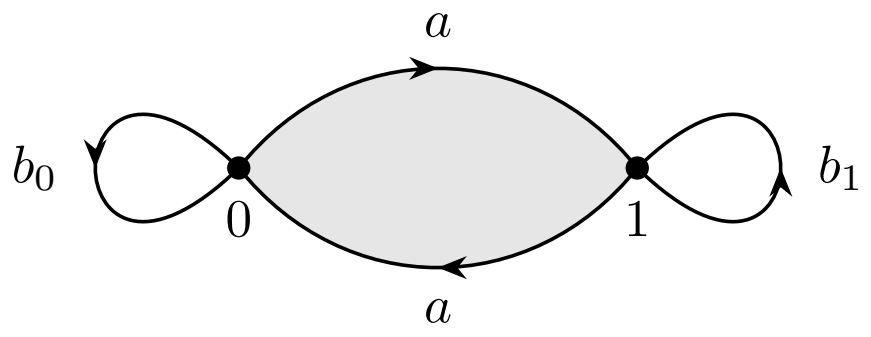

For example, take \(m=d=2\) and \(p_1=p_2=1\).
Under the assumption \eqref{eq:companion}, the double
cover branched over either component of \(L_w\)
contains two lifts of the other component.
Each lift is a topologically unknotted two-knot with
infinite cyclic knot group and nonstandard open
complement. Figure~\ref{fig:two} illustrates this calculation
in the case \(d=2\) and \(p=q=1\).

\subsection*{The cyclic surgery invariant}

Under the assumption \eqref{eq:companion},
Proposition~\ref{prop:coverlink} shows that the exponent
\(p_i\) is the largest integer \(d\geq2\) for which
\(\Lambda_{i,d}\) is smoothly ambiently isotopic to
the unlink, or \(1\) if no such integer exists.
Thus we can recover \(p_i\) from the cyclic covers
branched over the \(i\)th component of \(L_w\).

Although the meridian conjugacy classes, up to inversion
and permutation, are intrinsic to the compact exterior
and the open complement, the closed surgery manifold
\(Y_w\) has no distinguished meridian system.
To distinguish the manifolds \(X_w\), \(X_w^\circ\)
and \(Y_w\) without specifying meridians, we introduce
a diffeomorphism invariant of smooth \(4\)-manifolds
with finitely generated free fundamental groups,
which we call the \emph{cyclic surgery invariant}.

Recall that \(Y_w\) is obtained from \(X_w\) by
attaching a copy of \(H\) to each boundary component.
In the cyclic cover corresponding to \(\ker\chi_i\),
the copy of \(H\) associated with the \(i\)th component
lifts to a single copy of \(H\), whose core circle
represents \(x_i^d\).
Surgery on this circle with the lifted product framing
gives the ordinary surgery manifold of
\(\Lambda_{i,d}\).

The idea is to consider analogous surgery operations
for every element belonging to a free basis of the
fundamental group, rather than only for the meridians.
To formulate an invariant that also applies to
compact exteriors and open complements, we consider
whether the resulting manifolds admit smooth
\(\pi_1\)-injective embeddings into \(J_s\)
for some \(s\geq0\).

\begin{definition}\label{def:cyclic}
Let \(M\) be a connected orientable smooth \(4\)-manifold,
possibly with boundary, whose fundamental group
\(F=\pi_1 M\) is free of finite rank.
For each primitive class \(v\in H_1(M;\Z)\), write
\(\bar v=\{v,-v\}\).

The \emph{cyclic surgery invariant} \(\cD(M)\) is the
set of pairs \((\bar v,d)\), where \(d\geq2\), satisfying
the following conditions.
There exist an element \(y\) of a free basis of \(F\)
and a homomorphism
\[
    \chi\colon F\longrightarrow C_d
\]
such that \([y]\in\bar v\) and \(\chi(y)=1\).
Let \(\widetilde M\to M\) be the connected covering
corresponding to \(\ker\chi\).
There is a smoothly embedded circle in \(\Int\widetilde M\)
representing \(y^d\) and a choice of normal framing
such that surgery on this framed circle produces a
\(4\)-manifold admitting a smooth \(\pi_1\)-injective
embedding into \(J_s\) for some \(s\geq0\).
\end{definition}

Since \(\chi(y)=1\), the homomorphism \(\chi\) is
surjective and \(1,y,\ldots,y^{d-1}\) form a set of
coset representatives for \(\ker\chi\) in \(F\).
As these representatives commute with \(y^d\),
every conjugate of \(y^d\) in \(F\) is conjugate
to \(y^d\) in \(\ker\chi\).
Thus the free homotopy class of the lifted circle
is independent of the choice of basing and sheet.

Let \(g\colon M\to N\) be a diffeomorphism.
The induced isomorphism on fundamental groups identifies
each cyclic cover of \(M\) with the corresponding cyclic
cover of \(N\).
Under this identification, a framed circle representing
\(y^d\) is carried to a framed circle representing
\(g_*(y)^d\), and surgery on these circles produces
diffeomorphic manifolds.
Consequently,
\[
    (\bar v,d)\in\cD(M)
    \quad\Longleftrightarrow\quad
    (\overline{g_*(v)},d)\in\cD(N).
\]
Thus \(\cD(M)\) is a diffeomorphism invariant, with
the pairs identified via the induced isomorphism
on first homology.

If \(M\) is closed, the manifold obtained after surgery
is also closed. By compactness and invariance of domain,
any smooth embedding of this manifold into \(J_s\)
is a diffeomorphism.

\begin{lemma}\label{lem:restrict}
If \(j\colon M\hookrightarrow N\) is a smooth embedding inducing an
isomorphism on fundamental groups, then
\(\cD(N)\subseteq\cD(M)\) under the induced identification.
\end{lemma}
\begin{proof}
Suppose that \((\bar v,d)\in\cD(N)\), and choose
\(y\), \(\chi\) and a framed circle
\(\eta_N\subset\Int\widetilde N\) as in
Definition~\ref{def:cyclic}, where
\(\widetilde N\to N\) is the covering corresponding
to \(\ker\chi\).

Pulling back this covering along \(j\) gives a connected
covering \(\widetilde M\to M\) and an embedding
\[
    \widetilde j\colon\widetilde M\hookrightarrow
    \widetilde N
\]
inducing an isomorphism on fundamental groups.
In particular, we may identify both fundamental groups
with \(\ker\chi\).

Choose an embedded circle \(\eta_M\subset\Int\widetilde M\)
representing \(y^d\).
Since \(\widetilde j(\eta_M)\) and \(\eta_N\) are freely
homotopic in \(\widetilde N\), they are smoothly
ambiently isotopic.
We use this isotopy to transport the framing of
\(\eta_N\) to \(\widetilde j(\eta_M)\), and hence
obtain a framing of \(\eta_M\).

Choose a framed tubular neighborhood of \(\eta_M\)
in \(\Int\widetilde M\).
Using this neighborhood and its image under
\(\widetilde j\) for the respective surgeries gives
an embedding \(M'\hookrightarrow N'\).
This embedding induces an isomorphism on fundamental
groups, since both groups are obtained from
\(\ker\chi\) by quotienting by the normal closure
of \(y^d\).

By our choice of \(\eta_N\), the manifold \(N'\)
admits a smooth \(\pi_1\)-injective embedding into
some \(J_s\).
Composing the two embeddings shows that
\((\bar v,d)\in\cD(M)\).
\end{proof}

\begin{theorem}\label{thm:exact}
Suppose that \(K\) satisfies \eqref{eq:companion},
and let \(w=w_{\p}\).
Let \(M\) be any one of the manifolds
\(X_w^\circ\), \(X_w\) and \(Y_w\).
Denote by \(e_i\in H_1(M;\Z)\) the homology class
represented by the meridian \(x_i\).
Then
\begin{equation}\label{eq:spectrum}
    \cD(M)=
    \{(\bar e_i,d)\mid 1\leq i\leq m,\ d\geq2,\ d\mid p_i\}.
\end{equation}
\end{theorem}

\begin{proof}
Since the inclusions
\[
    X_w^\circ\hookrightarrow X_w\hookrightarrow Y_w
\]
induce isomorphisms on fundamental groups,
Lemma~\ref{lem:restrict} gives
\[
    \cD(Y_w)\subseteq\cD(X_w)\subseteq\cD(X_w^\circ).
\]
It therefore suffices to show that the right-hand side
of \eqref{eq:spectrum} is contained in \(\cD(Y_w)\),
and that \(\cD(X_w^\circ)\) is contained in the
right-hand side of \eqref{eq:spectrum}.

\medskip
\noindent\textit{Proof of the inclusion \(\supseteq\).}
Suppose that \(d\geq2\) and \(d\mid p_i\).
We take \(y=x_i\) and consider the homomorphism
\(\chi_i\colon F_m\to C_d\) defined above.
In the cyclic cover of \(Y_w\) corresponding to
\(\ker\chi_i\), the copy of \(H\) associated with the
\(i\)th component of \(L_w\) lifts to a single copy
of \(H\), whose core circle represents \(x_i^d\).

Recall from the construction of \(q_{i,d}\) preceding
Proposition~\ref{prop:coverlink} that the compact exterior
\(X_{\Lambda_{i,d}}\) is obtained from \(q_{i,d}^{-1}(X_w)\)
by attaching \(S^2\times D^2\) along the boundary component
lying over \(\partial\nu L_i\), using the lifted product
coordinates. The restriction of the cyclic cover of \(Y_w\) to \(X_w\)
is identified with the covering
\(q_{i,d}^{-1}(X_w)\to X_w\).
Using the same product coordinates in the construction
of \(Y_w\), surgery on the lifted core circle with the
lifted product framing gives exactly the above attachment.

For each \(k\ne i\), the copy of \(H\) associated with
\(L_k\) has \(d\) disjoint lifts, since \(\chi_i(x_k)=0\).
These \(d(m-1)\) copies of \(H\) remain attached along
the boundary components of \(X_{\Lambda_{i,d}}\).
Hence the resulting manifold is diffeomorphic to
\(Y_{\Lambda_{i,d}}\).

Since \(d\mid p_i\), Proposition~\ref{prop:coverlink}
implies that \(\Lambda_{i,d}\) is smoothly ambiently
isotopic to the \(d(m-1)\)-component unlink.
Its ordinary surgery manifold is therefore diffeomorphic
to \(J_{d(m-1)}\).
By Definition~\ref{def:cyclic}, we conclude that
\[
    (\bar e_i,d)\in\cD(Y_w).
\]

\medskip
\noindent\textit{Proof of the inclusion \(\subseteq\).}
Suppose that \((\bar v,d)\in\cD(X_w^\circ)\),
and choose \(y\), \(\chi\) and a framed embedded circle
as in Definition~\ref{def:cyclic}.
Let \(\widetilde X\to X_w^\circ\) be the connected
covering corresponding to \(\ker\chi\). We first show that
\begin{equation}\label{eq:necessary}
    w=1\quad\text{in }F_m/\NN{y^d}.
\end{equation}

Since \(w\) belongs to the commutator subgroup of \(F_m\),
we have \(\chi(w)=0\).
Hence each component of the preimage of \(E\) in
\(\widetilde X\) maps diffeomorphically onto \(E\).
Let \(\widetilde E\) be one such component.
Since the inclusion
\(\partial\widetilde E\hookrightarrow\widetilde E\)
induces an isomorphism on fundamental groups,
van Kampen's theorem shows that the inclusion
\[
    \widetilde X\setminus\Int\widetilde E
    \hookrightarrow\widetilde X
\]
also induces an isomorphism on fundamental groups.

We may therefore choose an embedded circle representing
\(y^d\) that is disjoint from \(\widetilde E\).
As in the proof of Lemma~\ref{lem:restrict}, we can
transport the original framing to this circle by an
ambient isotopy without changing the diffeomorphism
type of the manifold obtained after surgery.

In particular, the resulting manifold contains
\(\widetilde E\) and admits a smooth
\(\pi_1\)-injective embedding into some \(J_s\).
If the inclusion of \(\widetilde E\) into the resulting
manifold induced a nontrivial homomorphism on fundamental
groups, composing it with the \(\pi_1\)-injective
embedding into \(J_s\) would give an essential embedding
of \(\widetilde E\) into \(J_s\).
Since \(\widetilde E\cong E\), this would contradict
Theorem~\ref{thm:essential} and \eqref{eq:companion}.
Hence the inclusion of \(\widetilde E\) into the resulting
manifold induces the trivial homomorphism on fundamental
groups.
It follows that the image of a generator of
\(\pi_1\widetilde E\) in \(\ker\chi\) lies in
\[
    \NN{y^d}_{\ker\chi}\subseteq\NN{y^d}_{F_m}.
\]
Since this image is conjugate to \(w\) or \(w^{-1}\)
in \(F_m\), this proves \eqref{eq:necessary}.

We now use \eqref{eq:necessary} to determine the
possible homology classes of \(y\).
Write
\[
    [y]=\sum_{i=1}^m u_i e_i,
    \qquad u_i\in\Z.
\]
For each \(\theta=(\theta_1,\ldots,\theta_m)\in\R^m\),
define a homomorphism
\[
    \rho_\theta\colon F_m\longrightarrow
    \operatorname{Isom}^{+}(\mathbb C),
\]
where \(\operatorname{Isom}^{+}(\mathbb C)\) denotes the
group of orientation-preserving Euclidean isometries
of the complex plane.
We define \(\rho_\theta\) by sending \(x_i\) to the
rotation through angle \(2\pi\theta_i\) about \(0\)
for \(i<m\), and about \(1\) for \(i=m\).

Since \(u_i\) is the exponent sum of \(x_i\) in \(y\)
and rotation angles add under composition of
orientation-preserving Euclidean isometries,
the rotation angle of \(\rho_\theta(y)\) is
\[
    2\pi\sum_{i=1}^m u_i\theta_i
    \pmod{2\pi}.
\]
In particular, if \(\theta\) lies on the affine
hyperplane
\[
    \sum_{i=1}^m u_i\theta_i=\frac{1}{d},
\]
then \(\rho_\theta(y)\) has rotation angle \(2\pi/d\).
Since \(d\geq2\), this angle is nonzero modulo \(2\pi\).
Thus \(\rho_\theta(y)\) is a rotation about some point
in the complex plane, and consequently
\[
    \rho_\theta(y^d)=\rho_\theta(y)^d
    =\id_{\mathbb C}.
\]

On the other hand, writing
\[
    \lambda_i=\exp(2\pi\mathrm{i}p_i\theta_i),
\]
we see that \(x_i^{p_i}\) acts by \(z\mapsto\lambda_i z\)
for \(i<m\), while \(x_m^{p_m}\) acts by
\(z\mapsto\lambda_m z+1-\lambda_m\).
Consider two orientation-preserving Euclidean isometries
\(\alpha(z)=az\) and \(\beta(z)=bz+c\), where
\(a,b,c\in\mathbb C\) and \(|a|=|b|=1\).
Since
\[
    \alpha\beta\alpha^{-1}(z)=bz+ac,
    \qquad
    \beta^{-1}(z)=b^{-1}(z-c),
\]
we obtain
\[
    [\alpha,\beta](z)
    =\alpha\beta\alpha^{-1}\beta^{-1}(z)
    =z+(a-1)c.
\]
Thus their commutator is a translation by \((a-1)c\).
Applying this calculation successively to the nested
commutator \(w=w_{\p}\), we find that \(w\) acts
as translation by
\begin{equation}\label{eq:translation}
    (1-\lambda_m)\prod_{i<m}(\lambda_i-1).
\end{equation}

By \eqref{eq:necessary}, every action of \(F_m\)
in which \(y^d\) acts trivially must also send \(w\)
to the identity.
Consequently, the expression in \eqref{eq:translation}
vanishes at every point of the hyperplane
\[
    \sum_{i=1}^m u_i\theta_i=\frac{1}{d}.
\]
Equivalently, this hyperplane is contained in the union
of the coordinate hyperplanes
\[
    p_i\theta_i=k,
    \qquad 1\leq i\leq m,\quad k\in\Z.
\]
It follows that one of these coordinate hyperplanes
coincides with the hyperplane defined by the \(u_i\).
Indeed, any bounded ball meets only finitely many of
these coordinate hyperplanes, and a finite union of
proper affine subspaces cannot cover a relatively
open subset of a hyperplane.

Thus \(u_j=0\) for every \(j\ne i\), for some \(i\).
Since \([y]\) is primitive, we must have \(u_i=\pm1\).
It follows that \([y]=\pm e_i\) and
\[
    p_i\left(\frac{\pm1}{d}\right)\in\Z.
\]
Therefore \(\bar v=\bar e_i\) and \(d\mid p_i\),
which proves the reverse inclusion.
\end{proof}
We now prove Theorem~\ref{thm:B}.

\begin{proof}[Proof of Theorem~\ref{thm:B}]
Let \(w=w_{\p}\), and let \(M\) be any one of the
manifolds \(X_w^\circ\), \(X_w\) and \(Y_w\).
We show that the diffeomorphism type of \(M\)
determines the tuple \(\p=(p_1,\ldots,p_m)\)
up to permutation.

By Theorem~\ref{thm:exact}, the integers \(d\) for which
\((\bar e_i,d)\in\cD(M)\) are precisely the divisors
of \(p_i\) greater than \(1\).
Hence, whenever \(p_i\geq2\), we have
\[
    p_i=\max\{d\mid(\bar e_i,d)\in\cD(M)\}.
\]
Moreover, since \(e_1,\ldots,e_m\) form a basis of
\(H_1(M;\Z)\), the sets \(\bar e_1,\ldots,\bar e_m\)
are pairwise distinct.
Thus, for each \(\bar v\) appearing as the first entry
of a pair in \(\cD(M)\), taking the largest integer
\(d\) such that \((\bar v,d)\in\cD(M)\) recovers one
of the exponents greater than \(1\).
In this way, we recover all the exponents greater
than \(1\), counted with multiplicity.

Let \(k\) be the number of distinct homology classes
modulo sign occurring as the first entries of pairs
in \(\cD(M)\).
Since \(H_1(M;\Z)\) has rank \(m\), exactly \(m-k\)
of the exponents are equal to \(1\).
Hence \(\cD(M)\), together with the rank of
\(H_1(M;\Z)\), determines \(\p\) up to permutation.

A diffeomorphism preserves the rank of the first
homology group and identifies the cyclic surgery
invariants via the induced isomorphism on first homology.
Consequently, if \(\p'\) is not a permutation of \(\p\),
then the corresponding compact exteriors, open complements
and ordinary surgery manifolds are not diffeomorphic.

Taking \(\p=(n,1,\ldots,1)\) for \(n\geq2\) therefore
gives the required infinite family of exotic Brunnian
links.
\end{proof}

Under the assumption \eqref{eq:companion}, the cyclic
surgery invariant also provides an obstruction to
smooth embeddings between the manifolds constructed above.
Let \(p\) and \(q\) be distinct primes, and consider the
satellite links corresponding to the tuples
\((p,\ldots,p)\) and \((q,\ldots,q)\).
By Theorem~\ref{thm:exact}, the second entries of the
pairs in their cyclic surgery invariants are precisely
\(p\) and \(q\), respectively.
It follows from Lemma~\ref{lem:restrict} that there is
no smooth embedding between their open complements
in either direction inducing an isomorphism on
fundamental groups.
The same conclusion holds for their compact exteriors.
\subsection*{Exotic Brunnian disk links}

We now establish a relative version of
Theorem~\ref{thm:B} for disk links in \(D^4\).
The idea is to realize the unlink \(U_m\) as the double
of a collection of standard disks in \(D^4\).
By choosing the axis entirely in one of the two
\(4\)-balls, we can perform the satellite construction
without modifying the disks in the other \(4\)-ball.
This allows us to construct disk links with the same
boundary, which recover the sphere links of
Theorem~\ref{thm:B} when capped off with the same
collection of standard disks.

\begin{corollary}\label{cor:disks}
Suppose that \(K\) satisfies \eqref{eq:companion}.
For every \(m\geq2\), let \(\Delta\) be a standard
\(m\)-component disk link in \(D^4\).
Then there exist infinitely many smooth \(m\)-component
disk links in \(D^4\) with boundary \(\partial\Delta\)
satisfying the following properties:
\begin{enumerate}
    \item Each link is topologically ambiently isotopic
    to \(\Delta\) relative to \(\partial D^4\), but no
    diffeomorphism of \(D^4\) carries it to \(\Delta\).

    \item Every proper sublink is smoothly ambiently
    isotopic to the corresponding sublink of \(\Delta\)
    relative to \(\partial D^4\).

    \item The compact exteriors of these disk links are
    pairwise nondiffeomorphic, as are their interiors.
\end{enumerate}
Moreover, gluing each of these disk links to a fixed
copy of \(\Delta\) in a second \(4\)-ball along their
common boundary gives a family of exotic Brunnian
sphere links as in Theorem~\ref{thm:B}.
\end{corollary}

\begin{proof}
Identify \(D^4\) with \(D^2\times D^2\), after rounding
corners, and let \(\Delta\) consist of the disks
\[
    \Delta_i=\{q_i\}\times D^2,\qquad 1\leq i\leq m,
\]
where \(q_1,\ldots,q_m\) are distinct interior points
of the first factor.
Choose pairwise disjoint embedded arcs \(\alpha_i\)
joining the points \(q_i\) to the boundary of the
first factor, with interiors contained in \(\Int D^2\).
The products \(B_i=\alpha_i\times D^2\) are pairwise
disjoint \(3\)-balls. The boundary of each \(B_i\)
consists of two disks meeting along their common
boundary, one of which is \(\Delta_i\) and the other
is contained in \(\partial D^4\).

Doubling each \(B_i\) along the disk contained in
\(\partial D^4\) gives a \(3\)-ball bounded by the
double of \(\Delta_i\).
Since these \(3\)-balls are pairwise disjoint,
the double of \(\Delta\) is smoothly ambiently
isotopic to the unlink \(U_m\).

Write \(S^4=D^4_+\cup_{S^3}D^4_-\), where \(D^4_+\)
and \(D^4_-\) are the two copies of \(D^4\).
We first show that the axis of the satellite construction
can be chosen entirely in \(D^4_+\).
Let \(R\) be the surface obtained from the first factor
\(D^2\) by removing small open disks around the \(q_i\).
Let \(P\) denote the compact exterior of \(\partial\Delta\)
in \(\partial D^4\). In our product coordinates,
\[
    P=(R\times S^1)
    \cup_{\partial D^2\times S^1}
    (\partial D^2\times D^2),
\]
where \(\partial D^2\) denotes the outer boundary
component of \(R\).
By van Kampen's theorem, the inclusion
\(R\times S^1\hookrightarrow P\) induces a surjective
homomorphism on fundamental groups whose kernel is
generated by the second factor \(S^1\).
It follows that the inclusion
\[
    P\hookrightarrow R\times D^2
\]
induces an isomorphism on fundamental groups.

Since \(V_m\) is obtained by gluing two copies of
\(R\times D^2\) along \(P\), van Kampen's theorem
shows that the inclusion of either copy of
\(R\times D^2\) into \(V_m\) induces an isomorphism
on fundamental groups.

Therefore, we may choose the axis \(\gamma\)
representing \(w=w_{\p}\) and its tubular neighborhood
\(T\) entirely in the interior of the disk exterior in
\(D^4_+\).
Perform the satellite construction as in
Section~\ref{sec:axis}.
Since \(f\) is defined on a neighborhood of \(D^4_-\),
we may postcompose \(f\) with an ambient diffeomorphism
isotopic to the identity so that it agrees with the
original inclusion on \(D^4_-\) and a collar of its
boundary.
We apply the same diffeomorphism to \(K\), \(\nu K\)
and \(E\), retaining the original notation.
The resulting sphere link \(L_w\) therefore consists
of a disk link \(\Delta_{\p}\) in \(D^4_+\) and the
original standard disks in \(D^4_-\).

The homeomorphism carrying \(L_w\) to \(U_m\) constructed
in the proof of Proposition~\ref{prop:top} now fixes
\(D^4_-\) pointwise.
Its restriction to \(D^4_+\) carries \(\Delta_{\p}\)
to \(\Delta\) and fixes the boundary pointwise.
By the Alexander trick, \(\Delta_{\p}\) is topologically
ambiently isotopic to \(\Delta\) relative to
\(\partial D^4\).

Consider a nonempty proper sublink of \(\Delta_{\p}\).
Since deleting any generator from \(w_{\p}\) makes
the word trivial, the axis \(\gamma\) is nullhomotopic
in the exterior of the corresponding sublink of
\(\Delta\).
As in the proof of Proposition~\ref{prop:criterion},
there exists a diffeomorphism
\(\psi\colon D^4_+\to D^4_+\), equal to the identity
near \(\partial D^4_+\) and fixing the retained disks
pointwise, such that \(\psi(T)\) is disjoint from
the balls \(B_i\) associated with these disks.

The balls \(\psi^{-1}(B_i)\) are therefore disjoint
from \(T\) and agree with the original balls \(B_i\)
near \(\partial D^4_+\).
Applying \(f\) gives pairwise disjoint \(3\)-balls,
each of whose boundary consists of the corresponding
disk \(f(\Delta_i)\) of \(\Delta_{\p}\) and the original
disk in \(\partial D^4_+\).
Moreover, since \(f\) agrees with the inclusion near
\(\partial D^4_+\), the balls \(f(\psi^{-1}(B_i))\)
agree with \(B_i\) near \(\partial D^4_+\).

Identify each \(B_i\) with a half-ball, so that its
flat face is contained in \(\partial D^4_+\) and its
curved face is \(\Delta_i\).
Using \(f\circ\psi^{-1}\), we transport these
coordinates to the ball \(f(\psi^{-1}(B_i))\),
whose curved face is \(f(\Delta_i)\).
Since \(f\circ\psi^{-1}\) agrees with the identity
near \(\partial D^4_+\), the two coordinate
identifications agree near the flat face.

By compressing the height coordinate of the half-ball
while keeping it fixed near zero, we can isotope each
curved face towards the flat face, fixing a neighborhood
of its boundary.
Using the same compression in both balls, we obtain
isotopies carrying \(\Delta_i\) and \(f(\Delta_i)\)
to the same disk near \(\partial D^4_+\).

Since the respective \(3\)-balls are pairwise disjoint,
these isotopies can be performed simultaneously for
all the retained components and extend to ambient
isotopies relative to \(\partial D^4\).
Hence the proper sublink of \(\Delta_{\p}\) is smoothly
ambiently isotopic to the corresponding sublink of
\(\Delta\) relative to \(\partial D^4\).

Let \(A_{\p}\) denote the compact exterior of
\(\Delta_{\p}\).
Since the same replacement of \(T\) by \(E\) takes
place in the disk exterior and the sphere link exterior,
van Kampen's theorem gives that the inclusion
\(A_{\p}\hookrightarrow X_w\) induces an isomorphism
on fundamental groups.
Consequently, Lemma~\ref{lem:restrict} gives
\[
    \cD(Y_w)\subseteq\cD(A_{\p})
    \subseteq\cD(\Int A_{\p}).
\]
On the other hand, \(\Int A_{\p}\) contains \(E\),
and the image of \(\pi_1 E\) in \(F_m\) is
\(\langle w\rangle\), up to conjugacy.
The argument proving the reverse inclusion in
Theorem~\ref{thm:exact} therefore applies equally
to \(\Int A_{\p}\).
Together with \eqref{eq:spectrum}, this gives
\[
    \cD(A_{\p})=\cD(\Int A_{\p})
    =\{(\bar e_i,d)\mid 1\leq i\leq m,\ d\geq2,\ d\mid p_i\}.
\]
As in the proof of Theorem~\ref{thm:B}, the
diffeomorphism type of either \(A_{\p}\) or
\(\Int A_{\p}\) determines \(\p\) up to permutation.

Finally, recall that \(E\) is contained in \(\Int A_{\p}\)
and that its inclusion is an essential embedding.
If either \(A_{\p}\) or \(\Int A_{\p}\) admitted a smooth
\(\pi_1\)-injective embedding into \(J_m\), then composing
the two embeddings would give an essential embedding of
\(E\) into \(J_m\), contradicting
Theorem~\ref{thm:essential} and \eqref{eq:companion}.
On the other hand, the standard disk exterior \(H_m\)
and its interior both admit smooth \(\pi_1\)-injective
embeddings into \(J_m\), since \(J_m\) is the double
of \(H_m\).
It follows that
\[
    A_{\p}\ncong H_m,\qquad
    \Int A_{\p}\ncong\Int H_m.
\]
In particular, no diffeomorphism of \(D^4\) carries
\(\Delta_{\p}\) to \(\Delta\).

Taking \(\p=(n,1,\ldots,1)\) for \(n\geq2\)
gives the required infinite family.
\end{proof}

\appendix
\section{Unlinking in other dimensions}
\label{app:unlinking}

\begin{proposition}
Let \(n\geq 1\) with \(n\ne 2\).
If a smooth link of \(n\)-spheres in \(S^{n+2}\)
is topologically ambiently isotopic to the unlink,
then it is smoothly ambiently isotopic to the unlink.
\end{proposition}

\begin{proof}
Let \(L\) be such a link with \(m\) components.
Since \(L\) is topologically ambiently isotopic to the
unlink, its complement is homotopy equivalent to
\[
    \bigvee_{i=1}^{m} S^1
    \vee
    \bigvee_{i=1}^{m-1} S^{n+1}.
\]
In particular, its complement has normalized
Lusternik--Schnirelmann category one.
By Komatsu's theorem~\cite[Theorem~1]{Komatsu}
and its correction~\cite{Correction}, it suffices
to show that \(L\) is a \textit{boundary link}, that is,
its components bound pairwise disjoint compact
orientable smooth \((n+1)\)-manifolds in \(S^{n+2}\).

Let \(X=S^{n+2}\setminus\Int\nu L\) be the compact
exterior of \(L\).
Since \(L\) is topologically ambiently isotopic to
the unlink, there is a homeomorphism of their
complements identifying the meridians of corresponding
components up to conjugacy and inversion.
By choosing based meridians of the unlink that form
a free basis and transporting them to the complement
of \(L\), we obtain a free basis \(x_1,\ldots,x_m\)
of \(\pi_1 X\), where \(x_i\) is a based meridian
of the \(i\)th component of \(L\).

Since the wedge of \(m\) circles is a \(K(F_m,1)\),
there exists a continuous map
\[
    f\colon X\longrightarrow\bigvee_{i=1}^m S^1
\]
inducing the isomorphism on fundamental groups
that sends \(x_i\) to the generator represented
by the \(i\)th circle.

Since \(H^2(S^n;\Z)=0\), the oriented normal bundle
of each component is trivial.
For \(n\geq 3\), the restriction of the map to each
boundary component \(S^n\times S^1\) is homotopic
to projection onto the corresponding circle in the
wedge.
For \(n=1\), the longitude commutes with the meridian
and hence maps to a power of it.
Changing the framing by an appropriate integer
makes the longitude map trivially.
Thus, in either case, we may arrange that the map
on each boundary component is projection onto
the corresponding circle.

Choose distinct points \(p_i\) in the respective
circles of \(\bigvee_{i=1}^m S^1\), away from the
wedge point. We may arrange that \(f\) is given by
the projection onto the corresponding circle near
each boundary component of \(X\), and that \(f\)
is smooth and transverse to \(p_i\) near
\(f^{-1}(p_i)\).
Then
\[
    V_i=f^{-1}(p_i),\qquad 1\leq i\leq m,
\]
are pairwise disjoint compact orientable smooth
\((n+1)\)-manifolds in \(X\), with
\[
    \partial V_i=S^n\times\{p_i\}
    \subset\partial\nu L_i.
\]
Since \(\partial V_i\) is connected, we may replace
\(V_i\) by its unique connected component with
nonempty boundary.

Using the chosen identification
\(\nu L_i\cong S^n\times D^2\), extend \(V_i\)
through \(\nu L_i\) by attaching
\(S^n\times[0,p_i]\), where \([0,p_i]\) denotes
the radial segment in \(D^2\) joining \(0\) to \(p_i\).
The resulting manifolds are pairwise disjoint compact
orientable smooth \((n+1)\)-manifolds in \(S^{n+2}\),
with boundaries \(L_i\), respectively.
Hence \(L\) is a boundary link.

Komatsu's theorem now gives pairwise disjoint
smoothly embedded \((n+1)\)-disks bounded by the
components of \(L\).
Since the spanning disks are pairwise disjoint,
we may simultaneously isotope the components of
\(L\) to small standard \(n\)-spheres in disjoint
coordinate neighborhoods.
Hence \(L\) is smoothly ambiently isotopic to
the unlink.
\end{proof}


\begin{thebibliography}{10}

\bibitem{AP}
A.~Akhmedov and B.~D. Park, \emph{Homotopy \(4\)-spheres, projective planes, and
  circle surgery}, preprint,
  \href{https://arxiv.org/abs/2612.08655v2}{arXiv:2612.08655v2}, 2026.

\bibitem{AKMR}
D.~Auckly, H.~J. Kim, P.~Melvin, and D.~Ruberman, \emph{Stable isotopy in four
  dimensions}, \href{https://doi.org/10.1112/jlms/jdu075}{J. Lond. Math. Soc.
  (2)} \textbf{91} (2015), 439--463.

\bibitem{BBMT}
V.~Bais, Y.~Benyahia, O.~Malech, and R.~Torres, \emph{A recipe for exotic
  2-links in closed 4-manifolds whose components are topological unknots},
  \href{https://doi.org/10.2140/pjm.2025.338.35}{Pacific J. Math.} \textbf{338}
  (2025), 35--62.

\bibitem{Bais}
V.~Bais, A.~{Di Prisa}, D.~Hartman, C.-S. Hsueh, M.~Kegel, A.~Merz,
  M.~Pencovitch, A.~Ray, D.~Santoro, P.~Tru{\"o}l, and L.~Wakelin, \emph{On the
  detection of knots by their traces in high dimensions},
  \href{https://doi.org/10.1112/plms.70226}{Proc. Lond. Math. Soc. (3)}
  \textbf{133} (2026), e70226.



  \bibitem{CP}
A.~Conway and M.~Powell,
\emph{Embedded surfaces with infinite cyclic knot group},
Geom. Topol. \textbf{27} (2023), 739--821.

\bibitem{Conway}
A.~Conway,
\emph{Unknotting orientable surfaces},
arXiv:2609.06544 (2026).

\bibitem{FQ}
M.~H. Freedman and F.~Quinn, \emph{Topology of 4-manifolds}, Princeton
  Mathematical Series, vol.~39,
  \href{https://archive.mpim-bonn.mpg.de/id/eprint/4789/1/FreedmanQuinn-TopologyOf4Manifolds-PMS39.pdf}{Princeton
  University Press}, Princeton, NJ, 1990.

\bibitem{Gompf}
R.~E. Gompf, \emph{Group actions, corks and exotic smoothings of
  {$\mathbb{R}^4$}}, \href{https://doi.org/10.1007/s00222-018-0819-8}{Invent.
  Math.} \textbf{214} (2018), 1131--1168.

  \bibitem{GompfProper}
R.~E. Gompf, \emph{Topologically trivial proper 2-knots},
  \href{https://doi.org/10.2140/gt.2025.29.71}{Geom. Topol.}
  \textbf{29} (2025), 71--125.

\bibitem{HKK}
K.~Hayden, A.~Kjuchukova, S.~Krishna, M.~Miller, M.~Powell, and N.~Sunukjian,
  \emph{Brunnian exotic surface links in the 4-ball},
  \href{https://doi.org/10.1307/mmj/20226312}{Michigan Math. J.} \textbf{75}
  (2025), 843--894.

\bibitem{Hirsch}
M.~W. Hirsch, \emph{Differential topology}, Graduate Texts in Mathematics,
  vol.~33, \href{https://doi.org/10.1007/978-1-4684-9449-5}{Springer-Verlag},
  New~York, 1976.

\bibitem{HKM}
M.~Hughes, S.~Kim, and M.~Miller, \emph{Non-isotopic splitting spheres for a
  split link in {$S^4$}}, \href{https://doi.org/10.1112/plms.70038}{Proc. Lond.
  Math. Soc. (3)} \textbf{130} (2025), e70038.

  \bibitem{Kanenobu}
T.~Kanenobu, \emph{Groups of higher dimensional satellite knots},
  \href{https://doi.org/10.1016/0022-4049(83)90088-9}{J. Pure Appl.
  Algebra} \textbf{28} (1983), 179--188.

\bibitem{KanenobuLinks}
\bysame, \emph{Satellite links with {Brunnian} properties},
  \href{https://doi.org/10.1007/BF01235782}{Arch. Math. (Basel)}
  \textbf{44} (1985), 369--372.

\bibitem{KaStable}
A.~Kawauchi, \emph{Ribbonness of a stable-ribbon surface-link, {I}. {A} stably
  trivial surface-link},
  \href{https://doi.org/10.1016/j.topol.2020.107522}{Topology Appl.}
  \textbf{301} (2021), 107522, revised text and supplement,
  \href{https://arxiv.org/abs/1804.02654v12}{arXiv:1804.02654v12} (2022).

\bibitem{KaFree}
\bysame, \emph{Triviality of a surface-link with meridian-based free
  fundamental group}, Transnatl. J. Math. Anal. Appl. \textbf{11} (2023),
  19--27, preprint version
  \href{https://arxiv.org/abs/1804.04269v3}{arXiv:1804.04269v3}.



\bibitem{KNT}
S.~Kim, G.~Nahm, and A.~Tatsuoka, \emph{Brunnian links of 3-balls in the
  4-sphere}, preprint,
  \href{https://arxiv.org/abs/2603.06554v1}{arXiv:2603.06554v1}, 2026.

  \bibitem{Kirby}
R.~Kirby (ed.), \emph{Problems in low-dimensional topology},
  in \href{https://doi.org/10.1090/amsip/002.2/02}{Geometric topology}
  (Athens, GA, 1993), AMS/IP Stud. Adv. Math., vol.~2, part~2,
  Amer. Math. Soc., Providence, RI, 1997, 35--473.

\bibitem{Komatsu}
K.~Komatsu, \emph{A boundary link is trivial if the {Lusternik--Schnirelmann}
  category of its complement is one},
  \href{https://doi.org/10.18910/11149}{Osaka J. Math.} \textbf{29} (1992),
  329--337.

\bibitem{Correction}
\bysame, \emph{Correction to {``A boundary link is trivial if the
  Lusternik--Schnirelmann category of its complement is one''}},
  \href{https://doi.org/10.18910/6686}{Osaka J. Math.} \textbf{31} (1994), 487.

\bibitem{LP}
F.~Laudenbach and V.~Po{\'e}naru, \emph{A note on 4-dimensional handlebodies},
  \href{https://doi.org/10.24033/bsmf.1741}{Bull. Soc. Math. France}
  \textbf{100} (1972), 337--344.

\bibitem{NiuBrunnian}
W.~Niu,
\emph{Brunnian spanning $3$-disks for the $2$-unlink
in the $4$-sphere},
arXiv:2603.05063 (2026).

\bibitem{Malech}
O.~Malech, \emph{Internal and external stabilization of exotic surfaces in
  4-manifolds}, preprint,
  \href{https://arxiv.org/abs/2409.20249v1}{arXiv:2409.20249v1}, 2024.

\bibitem{OAI}
{OpenAI}, \emph{A smoothly knotted two-sphere with infinite cyclic knot group},
  \href{https://github.com/openai/math/blob/14ea6cac63e09eabec378c78c21b8c106640cc33/preprints/A-smoothly-knotted-two-sphere-with-infinite-cyclic-knot-group-December-4-2026/paper.pdf}{preprint,
  \texttt{github.com/openai/math}}, 4~December 2026.

\bibitem{Ren}
Q.~Ren, \emph{Diary 1: {Initial} thoughts},
  \href{https://web.stanford.edu/~qren18/blog/s4pc/2026-12-05-initial-thoughts.html}{{S4PC}
  diary, online note}, 5~December 2026.

\bibitem{ST}
P.~Salvatore and V.~Turchin, \emph{On the smoothing theory delooping of disc
  diffeomorphism and embedding spaces},
  \href{https://doi.org/10.1007/s00209-026-04025-4}{Math. Z.} \textbf{313}
  (2026), Paper No. 30.

\bibitem{Stallings}
J.~R. Stallings, \emph{Topology of finite graphs},
  \href{https://doi.org/10.1007/BF02095993}{Invent. Math.} \textbf{71} (1983),
  551--565.

\end{thebibliography}
\end{document}